\documentclass[11pt,a4paper]{amsart}
\usepackage[a4paper,margin=27mm]{geometry}
\usepackage{amsmath,amssymb,amsthm,mathtools,microtype,enumitem}
\usepackage[T1]{fontenc}
\usepackage{lmodern}
\usepackage{xcolor}
\usepackage[colorlinks=true,linkcolor=blue!50!black,citecolor=blue!50!black,urlcolor=blue!50!black]{hyperref}
\numberwithin{equation}{section}
\newtheorem{theorem}{Theorem}[section]
\newtheorem{lemma}[theorem]{Lemma}
\newtheorem{proposition}[theorem]{Proposition}
\newtheorem{corollary}[theorem]{Corollary}
\theoremstyle{definition}
\theoremstyle{remark}\newtheorem{remark}[theorem]{Remark}
\newcommand{\R}{\mathbb R}
\newcommand{\Ltail}{\mathcal L_{2s}}
\newcommand{\loc}{\mathrm{loc}}
\newcommand{\supp}{\operatorname{supp}}

\newcommand{\one}{\mathbf1}
\newcommand{\E}{\mathcal E}
\title{A Sharp B\^ocher Theorem for the Fractional Laplacian}

\author[C.~Li]{Congming Li}
\address{School of Mathematical Sciences\\
Shanghai Jiao Tong University\\
Shanghai, 200240, China} 
\email{congming.li@sjtu.edu.cn}
\author[Q.~Shen]{Qizhen Shen}
\address{School of Mathematical Sciences\\
Shanghai Jiao Tong University\\
Shanghai, 200240, China} 
\email{zhuimengtiantang@sjtu.edu.cn}
\author[J.~Xie]{Jiongduo Xie}
\address{School of Mathematical Sciences\\
Shanghai Jiao Tong University\\
Shanghai, 200240, China}
\email{jiongduoxie@outlook.com}
\date{}
\begin{document}
\begin{abstract}
Let $n\ge2$ and $0<s<1$. We prove a sharp B\^ocher theorem for distributional solutions of $(-\Delta)^s u=f(x,u)$ in $B_1\setminus\{0\}$ under $f\ge-a-bu^p$, where $0\le a\in L^1(B_1)$ and $0\le b\in L^{q}(B_1)$. Assume that $u\in\Ltail(\R^n)$ is nonnegative in $B_1$. We show that $f(x,u)\in L^1_\loc(B_1)$
and $(-\Delta)^s u=f(x,u)+\mu\delta_0$ in $B_1$ for a unique constant $\mu\ge0$ whenever
\[
    \begin{cases}
        \dfrac{1}{q}+\dfrac{p(n-2s)}{n}<1,
        & 0<p\le1,\\[5pt]
        \dfrac{1}{q}+p-1\le\dfrac{2s}{n},
        & p>1.
    \end{cases}
\]
Radial counterexamples show that both ranges are optimal even for
$f(x,u)=-bu^p$. As $r\downarrow0$, the rescalings $r^{n-2s}u(r\,\cdot)$
converge to $\mu$ times the fundamental solution in the
$L^{n/(n-2s),\infty}(B_1)$ quasi-norm.
Under stronger two-sided growth assumptions, we obtain pointwise
asymptotics and characterize continuous removability by $\mu=0$.
\end{abstract}
\maketitle

\section{Introduction}

Let $n\ge2$, $0<s<1$, and $B_r=B_r(0)\subset\R^n$. The classical B\^ocher theorem \cite{ABR} states that every positive harmonic function $u$ in $B_1\setminus\{0\}$ admits
\[
    u(x)=\mu\Gamma(x)+H(x),
\]
for some constant $\mu\ge0$, where $\Gamma$ is the fundamental solution of $-\Delta$ and $H$ is harmonic in $B_1$.
Equivalently, we have $-\Delta u=\mu\delta_0$ in $\mathcal D'(B_1)$. Br\'ezis and Lions \cite{BL} established a
distributional analogue for nonnegative functions satisfying
$-\Delta u\ge g(x)-Mu$, where $M>0$ and $g$ is locally integrable
across the origin. For the fractional Laplacian, Li, Wu, and Xu
\cite[Theorem~4]{LWX} considered $(-\Delta)^s u=g(x)-c(x)u$ with $g\geq 0$ and $c$ bounded above. Li, Liu, Wu, and Xu
\cite[Theorem~1.3]{LLWX} treated distributional inequalities with lower-order terms. Klimsiak \cite{Klim} used probabilistic potential theory to extend
B\^ocher's theorem to a class of drift-perturbed L\'evy operators. For various extensions and applications of B\^ocher's theorem, we refer to \cite{ABR,ASS11,GY26,LWX26,LN14,Mos26,NPX18,SX16,VY89}. 

To see how the sign of the nonlinearity affects the singularity,
consider the two equations
\begin{equation}\label{equation-intro}
    (-\Delta)^s u=u^p
    \qquad\text{and}\qquad
    (-\Delta)^s u=-u^p,\qquad p>1.
\end{equation}
For $(-\Delta)^s u=u^p$, Chen and Quaas \cite{CQ} proved that a
nonnegative classical solution in $\Omega\setminus\{0\}$, with
$\Omega$ a smooth bounded domain containing the origin and $u=0$
outside $\Omega$, satisfies $u^p\in L^1(\Omega)$ and
$(-\Delta)^s u=u^p+\mu\delta_0$ in $\Omega$ for some $\mu\ge0$.
Moreover, $\mu=0$ if $p\ge n/(n-2s)$. Dunst and Klimsiak \cite{DK}
obtained a similar result for distribution solutions with strictly stable L\'evy operators.

A different threshold arises for the absorption equation $(-\Delta)^s u=-u^p$. Under zero exterior conditions, Chen and V\'eron \cite[Theorem~G]{CV} proved that every nonnegative solution satisfies $(-\Delta)^s u+u^p=\mu\delta_0$ for some finite $\mu\ge0$ when $1<p\le 1+2s/n$, whereas a strongly singular solution also exists when $1+2s/n<p<n/(n-2s)$. This classification leaves open whether the critical exponent $1+2s/n$ is specific to the precise absorption law or reflects an intrinsic threshold for the B\^ocher property governed solely by the growth of the negative
part of the nonlinearity.

To address this question, we consider $u\in\Ltail(\R^n)$
satisfying
\begin{equation}\label{intro-1.1}
    \begin{cases}
        (-\Delta)^s u=f(x,u)
        & \text{in }\mathcal D'(B_1\setminus\{0\}),\\
        u\ge0 & \text{a.e.\ in }B_1,
    \end{cases}
\end{equation}
with no sign restriction on $u$ outside $B_1$. We impose only the one-sided growth condition
\[
    f(x,t)\ge-a(x)-b(x)t^p\qquad\text{for a.e.\ }x\in B_1\text{ and all }t\ge0,
\]
where $p>0$, $0\le a\in L^1(B_1)$ and $0\le b\in L^{q}(B_1)$ with $1\le q\le\infty$. Our main purpose is to determine the sharp range of $(p,q)$ for which this condition alone guarantees that $f(\cdot,u)\in L^1_\loc(B_1)$ and
\[
    (-\Delta)^s u=f(x,u)+\mu\delta_0\quad\text{in }\mathcal D'(B_1)
\]
for some $\mu\ge0$, without any restriction on the growth of the positive part of $f$.

We use the normalization
\[
 (-\Delta)^s v(x)=c_{n,s}\,\mathrm{p.v.}\int_{\R^n}
 \frac{v(x)-v(y)}{|x-y|^{n+2s}}\,dy,\qquad
 c_{n,s}=\frac{4^s\Gamma(n/2+s)}{\pi^{n/2}|\Gamma(-s)|}.
\]
We write
\[
 \Ltail(\R^n)=\left\{v\in L^1_\loc(\R^n):
 \|v\|_{\Ltail(\R^n)}:=
 \int_{\R^n}\frac{|v(x)|}{1+|x|^{n+2s}}\,dx<\infty\right\}.
\]
Let $f:B_1\times[0,\infty)\to\R$ be a Carath\'eodory function and set $h(x)=f(x,u(x))$ for $x\ne0$ in $B_1$. Throughout the paper, we consider distributional solutions of \eqref{intro-1.1}. More precisely, we assume that $u\in\Ltail(\R^n)$, $u\ge0$ a.e.\ in $B_1$, and
\begin{equation}\label{class}
    \int_{\R^n}u(x)(-\Delta)^s\psi(x)\,dx
    =\int_{B_1\setminus\{0\}}h(x)\psi(x)\,dx
\end{equation}
for every $\psi\in C_c^\infty(B_1\setminus\{0\})$.
The left-hand
side is finite since $|(-\Delta)^s\psi(x)|\le\frac{C_\psi}{1+|x|^{n+2s}}$ and $u\in\Ltail(\R^n)$.
No integrability of $h$ near the origin is assumed.

Let $p>0$, $1\le q\le\infty$, and let $a,b\geq 0$ be functions such that, for a.e.\ $x\in B_1$ and all $t\ge0$,
\begin{equation}\label{growth}
    f(x,t)\ge-a(x)-b(x)t^p,\qquad
    a\in L^{1}(B_1),\quad b\in L^{q}(B_1),
\end{equation}
where the condition on $p$ and $q$ is
\begin{equation}\label{range}
    \begin{cases}
        \displaystyle\frac1{q}+\frac{p(n-2s)}n<1,
             &0<p\le1,\\[6pt]
        \displaystyle\frac1{q}+p-1\le\frac{2s}n,
             &p>1.
    \end{cases}
\end{equation}
We use the convention $1/\infty=0$ and write $q'$ for the H\"older conjugate of $q$.
Recall that the fundamental solution of $(-\Delta)^s$ is
\[
    \Phi(x)=\kappa_{n,s}|x|^{2s-n},\qquad
    \kappa_{n,s}=\frac{\Gamma((n-2s)/2)}
    {2^{2s}\pi^{n/2}\Gamma(s)},\qquad
    (-\Delta)^s\Phi=\delta_0\quad\text{in }\mathcal D'(\R^n).
\]

\smallskip
\subsection{Main Results}

We are now ready to state our first main result,
a sharp distributional B\^ocher theorem under the one-sided condition.

\begin{theorem}\label{main}
Assume $u\in\Ltail(\R^n)$ is a distributional solution of \eqref{intro-1.1} with $f$ satisfying \eqref{growth} and \eqref{range}. Then $h=f(\cdot,u(\cdot))\in L^1_\loc(B_1)$ and
there exists a unique constant $\mu\ge0$ such that
\begin{equation}\label{dirac}
    (-\Delta)^s u(x)=f(x,u(x))+\mu\delta_0\quad\text{in }\mathcal D'(B_1).
\end{equation}
Moreover, for every $0<r<1$, there exists
$H_r\in\Ltail(\R^n)\cap C^\infty(B_r)$ satisfying $(-\Delta)^sH_r=0$
in $B_r$ such that
\begin{equation}\label{localrepresentation}
    u=\mu\Phi+\Phi*(h\one_{B_r})+H_r\quad\text{a.e.\ in }B_r.
\end{equation}
\end{theorem}

The range \eqref{range} is sharp for the distributional identity \eqref{dirac}. Indeed, for every pair $(p,q)$ violating \eqref{range}, we construct a nonnegative coefficient $b\in L^{q}(B_1)$ and a distributional solution $u$ of \eqref{intro-1.1} for which there exist no $g\in L^1_\loc(B_1)$ and $\mu\in\R$ such that
\[
    (-\Delta)^s u=g+\mu\delta_0
    \quad\text{in }\mathcal D'(B_1).
\]

Our next result provides a priori estimates for $\mu$, $u$
and $h$, and shows how to recover $\mu$ from the $L^{t}$ norms
of $u$ on shrinking balls.
More precisely, under the rescaling
$u\mapsto\rho^{n-2s}u(\rho\,\cdot)$, the singular term
$\mu\Phi$ in \eqref{localrepresentation} remains invariant,
while the remainder converges to zero in the endpoint
weak Lebesgue space $L^{n/(n-2s),\infty}(B_1)$.

\begin{theorem}\label{integral}
Under the assumptions of Theorem~\ref{main}, let $\mu$ be given by
\eqref{dirac}. 

$(1)$ Then $u\in L^{n/(n-2s),\infty}_\loc(B_1)$. Moreover,
\begin{equation}\label{firsttieruniform}
    \mu+\|u\|_{L^{n/(n-2s),\infty}(B_{1/8})}
       +\int_{B_{1/8}}|h|\,dx\le C,
\end{equation}
where $C$ depends only on $n,s,p,q$, $\|a\|_{L^1(B_1)}$,
$\|b\|_{L^{q}(B_1)}$, and $\|u\|_{\Ltail(\R^n)}$.

$(2)$ For every $1\le t<n/(n-2s)$,
    \begin{equation}\label{normatom}
        \mu=\lim_{\rho\downarrow0}
        \frac{\|u\|_{L^{t}(B_\rho)}}
             {\|\Phi\|_{L^{t}(B_\rho)}}.
    \end{equation}
    
$(3)$ As $\rho\downarrow0$,
\begin{equation}\label{end-estimate}
    \rho^{n-2s}u(\rho\,\cdot)\longrightarrow\mu\Phi
    \quad\text{in }L^{n/(n-2s),\infty}(B_1)
\end{equation}
and hence in $L^{t}(B_1)$ for every $1\le t<n/(n-2s)$.
\end{theorem}

Theorem~\ref{integral} allows us to recover $\mu$ from
the $L^t$ norms of $u$ on shrinking balls.
A natural strengthening of this integral characterization
is the pointwise asymptotic formula $\mu=\lim_{x\to0}[u(x)/\Phi(x)].$
Clearly, the pointwise formula implies the integral
characterization for every $1\le t<n/(n-2s)$.
The converse, however, fails in general.
In fact, even the endpoint convergence in
\eqref{end-estimate} does not guarantee the existence
of the above pointwise limit.
As shown in Remark~\ref{rem:spikes} below,
the quotient $u(x)/\Phi(x)$ may be unbounded near the
origin even when $h\ge0$ and $\mu=0$.
This illustrates the need for additional control on
the positive part of the nonlinearity.


Under a two-sided power growth condition and stronger
integrability assumptions on the coefficients, our next
result establishes local H\"older continuity away from
the origin and identifies $\mu$ as the pointwise limit
of $u/\Phi$ at the origin.
We also obtain a quantitative estimate for the remainder
$u-\mu\Phi$ and characterize continuous removability
by the vanishing of $\mu$.

\begin{theorem}\label{profile}
In addition to the assumptions of Theorem~\ref{main}, suppose that for a.e. $x\in B_1$ and all $t\ge0$,
\begin{equation}\label{uppergrowth}
    f(x,t)\le a(x)+b(x)t^p,
\end{equation}
 and that $a\in L^{q_0}(B_1)$ for some $\frac n{2s}<q_0\le q$.
 
$(1)$ For every $0<\gamma<\min\{1,2s-n/q_0\}$, $u\in C^\gamma_\loc(B_1\setminus\{0\})$.
    
$(2)$ The constant $\mu$ in \eqref{dirac}
    is given by
    \begin{equation}\label{th1.3-mu-rep}
        \mu=\lim_{x\to0}\frac{u(x)}{\Phi(x)}.
    \end{equation}
    More precisely, set $\sigma:=p(n-2s)+n/q-2s$.
    For $0<|x|<1/32$, we have
    \begin{equation}\label{profileerror}
        \begin{aligned}
            |u(x)-\mu\Phi(x)|
            &\le C\bigl(1+\mu^p D_\sigma(|x|)\bigr),
        \end{aligned}
    \end{equation}
    where
    \[
        D_\sigma(r)=
        \begin{cases}
            1, & \sigma<0,\\
            (1+\log(1/r))^{1/q'}, & \sigma=0,\\
            r^{-\sigma}, & \sigma>0,
        \end{cases}
    \]
    and $C$ depends only on $n,s,p,q_0,q$,
    $\|a\|_{L^{q_0}(B_1)}$, $\|b\|_{L^{q}(B_1)}$ and $\|u\|_{\Ltail(\R^n)}$.
    
$(3)$
The following statements are equivalent.

        \qquad$(a)$ $\mu=0$.\qquad  $(b)$ $u(x)=o(\Phi(x))$ as $x\to0$.    
        
        \qquad$(c)$ $u$ admits a continuous weak extension across the origin.
\end{theorem}

By a \emph{continuous weak extension} of $u$ across the origin we mean
a function $\tilde u\in\Ltail(\R^n)\cap C(B_1)\cap H^s_\loc(B_1)$
that agrees with $u$ a.e.\ in $\R^n$ and satisfies, for every
$\varphi\in C_c^\infty(B_1)$,
\[
    \frac{c_{n,s}}2\iint_{\R^n\times\R^n}
    \frac{(\tilde u(x)-\tilde u(y))(\varphi(x)-\varphi(y))}
         {|x-y|^{n+2s}}\,dx\,dy
    =\int_{B_1}f(x,\tilde u(x))\varphi(x)\,dx.
\]

\begin{remark}[Concentration and pointwise asymptotics]\label{rem:spikes}
Let $r_j=2^{-j}$, $x_j=r_je_1$ and
$\varepsilon_j=r_j^{1+2/(n-2s)}/8$ for $j\ge1$.
Choose $0\le\eta\in C_c^\infty(B_1)$ with $\int_{B_1}\eta\,dx=1$ and set
\[
    h(x)=\sum_{j=1}^\infty r_j\varepsilon_j^{-n}
    \eta\bigl((x-x_j)/\varepsilon_j\bigr).
\]
Then $h\ge0$, $h\in C^{\infty}(B_{1}\setminus\{0\})$ and $\|h\|_{L^1(\R^n)}=\sum_j r_j<\infty$. Its potential
$u=\Phi*h\in\Ltail(\R^n)$ satisfies $(-\Delta)^s u=h$ in $\mathcal D'(B_1)$.
Taking $f(x,t)=h(x)$ and $a=b=0$, we obtain \eqref{end-estimate}
with $\mu=0$. On the other hand, the contribution of the $j$th summand alone gives
\[
    \frac{u(x_j)}{\Phi(x_j)}
    \ge C r_j\left(\frac{r_j}{\varepsilon_j}\right)^{n-2s}
    =\frac{C}{r_j}\longrightarrow\infty.
\]
\end{remark}

\smallskip
\subsection{Main Ideas of the Proofs}

The main difficulty in proving Theorem~\ref{main} is to establish
the integrability of $h$ near the origin under the one-sided
condition \eqref{growth}. This condition imposes no upper bound on
$h_+$, while the bound on $h_-$ involves $bu^p$, whose integrability
does not follow in general from $u\in L^1(B_1)$ alone.

The crucial observation is that it suffices to control $bu^p$.
Indeed, let $v=u\one_{B_1}$. Then $(-\Delta)^s v=k:=h+E$ in $B_1\setminus\{0\}$,
where $E$ is locally bounded in $B_1$. Once $bv^p$ is integrable
near the origin, so is $k_-$ by \eqref{growth}. Adding the local
Riesz potential of $k_-$ to $v$, we can apply the B\^ocher theorem
of Li, Liu, Wu and Xu \cite[Theorem~1.3]{LLWX} to obtain both the
integrability of $k_+$ and the nonnegative atom in \eqref{dirac}.

Since $pq'<n/(n-2s)$ by \eqref{range}, the weak estimate
\eqref{firsttieruniform} for $u$ would give the desired integrability
of $bu^p$. However, deriving this estimate from the representation
\eqref{localrepresentation} would already require $h$ to be integrable
near the origin.

\smallskip
\noindent\textit{The Kato--B\^ocher iteration.}
Our idea is to use the B\^ocher theorem to improve the integrability
of $u$ even before we know that $k_-$ is integrable. We first set
\[
    W=1+v+\Phi*\bigl((a+|E|)\one_{B_{1/2}}\bigr).
\]
Then $W\ge1+v$ and $(-\Delta)^s W\ge-bv^p$ in $B_{1/2}\setminus\{0\}$.

To illustrate the iteration, consider $0<p\le1$. By H\"older's
inequality, it suffices to show that $W\in L^{pq'}$ near the origin.
If $pq'\le1$, this follows from $W\in L^1$.

Suppose now that $W\in L^r(B_R)$ with $1\le r<pq'$ and $R\le1/2$.
By H\"older's inequality, $bW^{r/q'}\in L^1(B_R)$.
The key is to choose a concave power of $W$ whose fractional
Laplacian admits an integrable lower bound. Indeed, for
$\tau=1-p+r/q'$, the Kato-type inequality gives
\[
    (-\Delta)^s(W^\tau)\ge-bW^{r/q'}
    \quad\text{in }B_R\setminus\{0\}.
\]
We now add the local Riesz potential of $bW^{r/q'}$ to $W^\tau$
and apply the B\^ocher theorem. The weak estimate for Riesz potentials
then improves the integrability of $W$ on a smaller ball.
Each gain allows us to choose a larger power at the next step.
Under \eqref{range}, we thus pass from $L^1$ to $L^{pq'}$ in
finitely many steps.

For $p>1$, we write $bv^p=(bv^{p-1})v$ and apply the linear case
of the iteration. This requires $bv^{p-1}\in L^d$ for some $d>n/(2s)$.
If $1/q+p-1<2s/n$, this follows from $v\in L^1$.
At equality, this argument gives only $d=n/(2s)$. We show that
$W\in L^{1+\delta}$ near the origin for some $\delta>0$.
This slight gain suffices to start the iteration.

\smallskip
\noindent\textit{Recovery of the atomic coefficient.}
In \eqref{localrepresentation}, the rescaling in \eqref{end-estimate}
leaves $\mu\Phi$ unchanged and sends the $s$-harmonic term uniformly
to zero for fixed $R$. The weak $L^{n/(n-2s)}$ quasi-norm of the
rescaled potential is bounded by $C\|h\|_{L^1(B_R)}$. Letting
$R\downarrow0$ gives \eqref{end-estimate} and hence \eqref{normatom}.

The key to proving Theorem~\ref{profile} is to establish
the remainder estimate \eqref{profileerror}.
In view of \eqref{localrepresentation}, it suffices to
estimate the local Riesz potential of $|h|$.
To this end, we first use a three-point inequality for
the Riesz kernel to obtain $u\le C(1+\mu\Phi)$ near the origin.
The two-sided growth condition then gives
\[
    |h|\le a+Cb+C\mu^p b\Phi^p.
\]
Since the local Riesz potentials of $a$ and $b$ are bounded,
it remains to estimate the potential of $b\Phi^p$,
which yields \eqref{profileerror} and hence
\eqref{th1.3-mu-rep}.

\smallskip
\noindent\textit{Future direction.}
We believe that our method applies to more general nonlocal
operators as well as to mixed local--nonlocal operators.
We also expect our B\^ocher theorem to extend from isolated
singularities to singular sets of zero $s$-capacity.

\smallskip
\noindent\textit{Outline of the paper.}
In Section~\ref{sec:pre}, we localize the equation and establish the
potential estimates and the inequality for concave powers.
In Section~3, we develop the Kato--B\^ocher iteration.
In Section~\ref{sec:gain}, we obtain uniform $L^1(B_{3/16})$ bounds
for $k_-$ and $bv^p$ throughout the range \eqref{range}, including
the superlinear critical case.
In Section~\ref{sec:extension}, we prove Theorems~\ref{main}--\ref{profile}
by identifying the atom and deriving the integral and pointwise
asymptotics of $u$. Section~\ref{sec:superexample} establishes the
sharpness of \eqref{range} by radial counterexamples.
Appendix~\ref{app:reg} contains the local energy and interior
regularity estimates.

\section{Preliminary Estimates}\label{sec:pre}
We recall the following special case of the B\^ocher
theorem of Li, Liu, Wu and Xu \cite[Theorem~1.3]{LLWX}.
Let $0<s<1$ and $R>0$. If $Z\in\Ltail(\R^n)$ is
nonnegative a.e.\ in $\R^n$ and satisfies
\[
    (-\Delta)^s Z\ge0
    \quad\text{in }\mathcal D'(B_R\setminus\{0\}),
\]
then $(-\Delta)^s Z$ is a nonnegative Radon measure
in $B_R$.
\subsection{Localization}\label{sec:loc}
We first show that $h$ is locally integrable away from the origin.
\begin{lemma}\label{h-local}
Suppose that $u$ satisfies \eqref{class}. Then $h\in L^1_\loc(B_1\setminus\{0\})$.
\end{lemma}
\begin{proof}
For any compact set $K\subset B_1\setminus\{0\}$, choose $0\le\psi\in C_c^\infty(B_1\setminus\{0\})$ with $\psi=1$ on $K$.
Since
\[
    |(-\Delta)^s\psi(x)|
    \le\frac{C_\psi}{1+|x|^{n+2s}},
\]
\eqref{class} and $u\in\Ltail(\R^n)$, it follows that
\[
\begin{aligned}
    \left|\int_{B_1\setminus\{0\}}h\psi\,dx\right|=\left|\int_{\R^n}u(x)(-\Delta)^s\psi(x)\,dx\right|
    \le C\int_{\R^n}
    \frac{|u(x)|}{1+|x|^{n+2s}}\,dx=C\|u\|_{\Ltail(\R^n)}<\infty.
\end{aligned}
\]
Hence,
\begin{equation}
    \int_K|h|\,dx
    \le\int_{B_1\setminus\{0\}}(h_++h_-)\psi\,dx
    <\infty.
\end{equation}
$h\in L_{loc}^{1}(B_{1}\setminus\{0\})$ follows from the arbitrariness of $K$.
\end{proof}

Since $u$ may change sign outside $B_1$, we next
consider the truncation $v=u\one_{B_1}$.

\begingroup
\normalcolor
\begin{lemma}\label{lem:localization}
Let $u\in\Ltail(\R^n)$ be nonnegative a.e.\ in $B_1$ and satisfy
\eqref{class}. Assume that \eqref{growth} holds. Set
\begin{equation}\label{define-v}
    v:=u\one_{B_1}.
\end{equation}
Then $v\ge0$ a.e.\ in $\R^n$ and
\begin{equation}\label{v-L1}
    \|v\|_{L^1(\R^n)}\le 2\|u\|_{\Ltail(\R^n)}.
\end{equation}
For $x\in B_1$, define
\begin{equation}\label{define-E}
    E(x):=c_{n,s}\int_{\R^n\setminus B_1}
             \frac{u(y)}{|x-y|^{n+2s}}\,dy.
\end{equation}
Then $E\in L^\infty_\loc(B_1)$ and, for every $0<R<1$,
\begin{equation}\label{E-estimate}
    \|E\|_{L^\infty(B_R)}
    \le \frac{C}{(1-R)^{n+2s}}\|u\|_{\Ltail(\R^n)}.
\end{equation}
Moreover,
\begin{equation}\label{eq:localization-tail}
    (-\Delta)^s(v-u)=E\quad\text{in }\mathcal D'(B_1).
\end{equation}
In particular, setting $k:=h+E$, we have
$k\in L^1_\loc(B_1\setminus\{0\})$ and
\begin{equation}\label{define-k}
    (-\Delta)^s v=k\quad\text{in }\mathcal D'(B_1\setminus\{0\}).
\end{equation}
Finally, with $A:=a+|E|$, we have $k_-\le A+bv^p$ a.e.\ in $B_1$ and
\begin{equation}\label{A-estimate}
    \|A\|_{L^1(B_{1/2})}
    \le \|a\|_{L^1(B_{1/2})}+C\|u\|_{\Ltail(\R^n)}
    \le \|a\|_{L^1(B_1)}+C\|u\|_{\Ltail(\R^n)},
\end{equation}
where $C$ depends only on $n$ and $s$.
\end{lemma}
\begin{proof}
The $v\geq 0$ follows from \eqref{define-v}, and
\[
    \|v\|_{L^1(\R^n)}=\int_{B_1}|u(x)|\,dx
    \le 2\int_{B_1}\frac{|u(x)|}{1+|x|^{n+2s}}\,dx
    \le 2\|u\|_{\Ltail(\R^n)}.
\]
For $x\in B_R$ and $|y|\ge1$, we have $|x-y|\ge(1-R)|y|$. Hence,
\[
    |E(x)|\le\frac{c_{n,s}}{(1-R)^{n+2s}}
    \int_{|y|\ge1}\frac{|u(y)|}{|y|^{n+2s}}\,dy
    \le\frac{C}{(1-R)^{n+2s}}\|u\|_{\Ltail(\R^n)},
\]
which proves \eqref{E-estimate}.

For $\psi\in C_c^\infty(B_1)$, choose $R<1$ such that $\supp\psi\subset B_R$. By Fubini's theorem, we have
\[
\begin{aligned}
    \langle(-\Delta)^s(v-u),\psi\rangle
    &=-\int_{\R^n\setminus B_1}u(y)(-\Delta)^s\psi(y)\,dy\\
    &=c_{n,s}\int_{\R^n\setminus B_1}u(y)
       \int_{B_1}\frac{\psi(x)}{|x-y|^{n+2s}}\,dx\,dy
      =\int_{B_1}E(x)\psi(x)\,dx.
\end{aligned}
\]
This proves \eqref{eq:localization-tail}, which together with
\eqref{class} yields \eqref{define-k}. By Lemma~\ref{h-local}
and \eqref{E-estimate}, $k\in L^1_\loc(B_1\setminus\{0\})$.
Since $v=u$ a.e.\ in $B_1$, \eqref{growth} gives
$k_-\le h_-+|E|\le A+bv^p$ a.e.\ in $B_1$.
Finally, \eqref{A-estimate} follows from \eqref{E-estimate} with $R=1/2$.
\end{proof}
\endgroup

\subsection{Potential Estimates}
For an open set $O\subset\R^n$ and $1\leq \ell<\infty$, the weak space
$L^{\ell,\infty}(O)$ is defined by
$$L^{\ell,\infty}(O)=\{Z|\|Z\|_{L^{\ell,\infty}(O)}:=\sup_{t>0}t|\{x\in O:|Z(x)|>t\}|^{1/\ell}<\infty\}.$$
The following lemma localizes the classical weak endpoint estimate for Riesz potentials \cite[Chapter~V]{Stein}.
\begin{lemma}\label{nested}
Let $0<r<R$ and $\lambda$ be a signed Radon measure on $B_{R}$ with $|\lambda|(B_R)<\infty$. Define  
\begin{equation}\label{define-P}
    P(x):=\int_{B_R}\Phi(x-y)\,d\lambda(y).
\end{equation}
Then we have
\begin{equation}\label{weak-P}
    \|P\|_{L^{n/(n-2s),\infty}(B_r)}+\|P\|_{\Ltail(\R^n)}
    \le C|\lambda|(B_R).
\end{equation}
Moreover, if $Z\in\Ltail(\R^n)$ and $(-\Delta)^s Z=\lambda$ in $B_R$, then
\begin{equation}\label{estimate for Z}
    \|Z\|_{L^{n/(n-2s),\infty}(B_r)}\le C\big(\|Z\|_{\Ltail(\R^n)}+|\lambda|(B_R)\big),
\end{equation}
where $C$ depends only on $n,s,r,R$.
\end{lemma}
\begin{proof}
We first show that $P(x)$ is absolutely convergent almost everywhere. Let $S_0\subset\mathbb R^n$ be measurable with $0<|S_0|<\infty$. For every $y\in\mathbb R^n$ and $t>0$, we have
\begin{equation}\label{2.1-1}
  \int_{S_0}|x-y|^{2s-n}\,dx\le\int_{B_{t}(y)}|x-y|^{2s-n}dx+\int_{S_{0}\setminus B_{t}(y)}|x-y|^{2s-n}dx \le|S^{n-1}|\frac{t^{2s}}{2s}+|S_{0}|t^{2s-n}.
\end{equation}
Taking $t=|S_{0}|^{1/n}$ in \eqref{2.1-1}, we obtain
\begin{equation}\label{2.1-2}
    \int_{S_0}|x-y|^{2s-n}\,dx\le C |S_{0}|^{2s/n}.
\end{equation}

We integrate \eqref{2.1-2} over $B_R$ with respect to $d|\lambda|(y)$. By Tonelli's theorem, we obtain
\begin{equation}\label{estimate-P}
\begin{aligned}
    \int_{S_0}\left(\int_{B_R}\Phi(x-y)\,d|\lambda|(y)\right)dx
    = \int_{B_R}\left(\int_{S_0}\Phi(x-y)\,dx\right)d|\lambda|(y) 
    \le C|\lambda|(B_R)|S_0|^{2s/n}.
\end{aligned}
\end{equation}
Taking $S_0=B_N$ for each positive integer $N$, we see that $P(x)$ converges absolutely for a.e.\ $x\in\mathbb R^n$ and defines a
function in $L^1_{\mathrm{loc}}(\mathbb R^n)$.

Now fix $t>0$ and take $S_0=\{x\in B_r:|P(x)|>t\}$. Since for a.e.\ $x$,
$$|P(x)|\le\int_{B_R}\Phi(x-y)\,d|\lambda|(y),$$ 
estimate \eqref{estimate-P} gives
\begin{equation}\label{P-set-estimate}
    t|S_0|\le \int_{S_0}|P(x)|\,dx
    \le C|\lambda|(B_R)|S_0|^{2s/n}.
\end{equation}
Thus, we obtain 
$$t|S_0|^{(n-2s)/n}\le C|\lambda|(B_R).$$
Taking the supremum over $t>0$ yields
\begin{equation}\label{weak-P-1}
    \|P\|_{L^{n/(n-2s),\infty}(B_r)}
    \le C_{n,s}|\lambda|(B_R).
\end{equation}
Moreover, taking $S_0=B_{2R+2}$ in \eqref{2.1-2}, we get
\begin{equation}\label{2.1-3}
    \sup_{y\in B_R}\int_{B_{2R+2}}\Phi(x-y)\,dx\le C.
\end{equation}
For each $y\in B_R$ and $|x|\ge 2R+2$, we have $|x-y|\ge |x|/2$, and hence,
\begin{equation}\label{2.1-4}
    \frac{\Phi(x-y)}{1+|x|^{n+2s}}\le C|x|^{-2n}.
\end{equation}
Combining \eqref{2.1-3} and \eqref{2.1-4}, we get
\[
 \sup_{y\in B_R}\int_{\R^n}
 \frac{\Phi(x-y)}{1+|x|^{n+2s}}\,dx\le C .
\]
Similar to \eqref{estimate-P}, we obtain
\begin{equation}\label{P-L2s-1}
    \|P\|_{\Ltail(\R^n)}\le C|\lambda|(B_R).
\end{equation}
Together with \eqref{weak-P-1} and \eqref{P-L2s-1}, we get \eqref{weak-P}.

For $\psi\in C_c^\infty(B_R)$, we have
$$|(-\Delta)^s\psi(x)|\le C(1+|x|^{n+2s})^{-1}.$$
Hence,
\[
    \int_{B_R}\int_{\R^n}
    \Phi(x-y)\,|(-\Delta)^s\psi(x)|\,dx\,d|\lambda|(y)
    \le C|\lambda|(B_R)<\infty.
\]
Thus, by Fubini's theorem and $(-\Delta)^s\Phi=\delta_0$,
\begin{equation}\label{fundamental}
    \begin{aligned}
        \int_{\R^n}P(x)(-\Delta)^s\psi(x)\,dx
    =\int_{B_R}\left(\int_{\R^n}
      \Phi(x-y)(-\Delta)^s\psi(x)\,dx\right)d\lambda(y)
      =\int_{B_R}\psi(y)\,d\lambda(y).
    \end{aligned}
\end{equation}
Hence, $(-\Delta)^sP=\lambda$ in $\mathcal D'(B_R)$.

Set $H=Z-P$. Then $(-\Delta)^{s}H=0$ in $\mathcal D'(B_R)$. Applying
Lemma~\ref{regularity} with zero source on balls of radius $(R-r)/4$ centered in $B_r$, we obtain
\begin{equation}\label{estimate M}
     M:=\|H\|_{L^\infty(B_r)}\le C\|H\|_{\Ltail(\R^n)}\le C\bigl(\|Z\|_{\Ltail(\R^n)}+|\lambda|(B_R)\bigr).
\end{equation}
For every measurable set $S_0\subset B_r$, \eqref{estimate-P} gives
\[
\begin{aligned}
    \int_{S_0}|Z(x)|\,dx
    &\le C|\lambda|(B_R)|S_0|^{2s/n}+M|S_0|\\
    &\le \bigl(C|\lambda|(B_R)
         +M|B_r|^{(n-2s)/n}\bigr)|S_0|^{2s/n}
    \le C\bigl(|\lambda|(B_R)
         +\|Z\|_{\Ltail(\R^n)}\bigr)|S_0|^{2s/n}.
\end{aligned}
\]
Taking $S_0=\{x\in B_r:|Z(x)|>t\}$, we deduce that
\[
    t|S_0|^{(n-2s)/n}
    \le C
       \bigl(\|Z\|_{\Ltail(\R^n)}+|\lambda|(B_R)\bigr).
\]
Taking the supremum over $t>0$ proves \eqref{estimate for Z}.
\end{proof}
When $(-\Delta)^s Z$ is a nonnegative measure, its mass on interior balls can be controlled by $\|Z\|_{\Ltail(\R^{n})}$ alone.
\begin{corollary}
\label{rem:local-mass-bound}
Let $0<r<R<S$ and $Z\in\Ltail(\mathbb R^n)$. Suppose that $\nu:=(-\Delta)^s Z$ is a nonnegative Radon measure in $B_S$. Then
\[
    \nu(B_R)\le C_{n,s,R,S}\|Z\|_{\Ltail(\mathbb R^n)}.
\]
Moreover,
\[
    \|Z\|_{L^{n/(n-2s),\infty}(B_r)}\le C_{n,s,r,R,S}\|Z\|_{\Ltail(\mathbb R^n)}.
\]
\end{corollary}
\begin{proof}
Let $\chi\in C_c^\infty(B_S)$ be a smooth cutoff function with $0\le\chi\le1$, $\chi=1$ on $B_R$ and
\begin{equation}\label{L-bound}
    \|(-\Delta)^s\chi\|_{L^\infty(\R^n)}
    \le  C(S-R)^{-2s}.
\end{equation}

Since $\nu\ge0$ in $B_S$, we have
\begin{equation}\label{eq:cutoff-pairing}
\begin{aligned}
    \nu(B_R)
    &\le \int_{B_S}\chi\,d\nu
     = \int_{\mathbb R^n}Z(x)(-\Delta)^s\chi(x)\,dx\\
    &\le C(S-R)^{-2s}\|Z\|_{L^1(B_S)}
       +\int_{\mathbb R^n\setminus B_S}
          Z_-(x)|(-\Delta)^s\chi(x)|\,dx.
\end{aligned}
\end{equation}
For $|x|\ge 2S$ and $y\in B_S$, we have $|x-y|\ge |x|/2$. Thus,
\begin{equation}\label{Outer 2S}
    |(-\Delta)^s\chi(x)|
    =c_{n,s}\int_{B_S}\frac{\chi(y)}{|x-y|^{n+2s}}\,dy
    \le c_{n,s}\left(\frac{2}{|x|}\right)^{n+2s}|B_S|
    \le C S^n|x|^{-n-2s}.
\end{equation}
Combining \eqref{L-bound} and \eqref{Outer 2S}, we have, for all $x\in\mathbb R^n$,
\[
    |(-\Delta)^s\chi(x)|
    \le \frac{C(1+S^{n+2s})}{(S-R)^{2s}}
         (1+|x|^{n+2s})^{-1}.
\]
Consequently,
\begin{equation}\label{cutoff-2}
    \nu(B_R)\le \frac{C(1+S^{n+2s})}{(S-R)^{2s}}
         \|Z\|_{\Ltail(\mathbb R^n)}.
\end{equation}
Finally, applying \eqref{estimate for Z} from Lemma \ref{nested} on $B_r\Subset B_R$ and using $|\nu|(B_R)=\nu(B_R)$, we obtain
\[
\begin{aligned}
    \|Z\|_{L^{n/(n-2s),\infty}(B_r)}\le C\bigl(\|Z\|_{\Ltail(\mathbb R^n)}+\nu(B_R)\bigr) \le C\|Z\|_{\Ltail(\mathbb R^n)}.
\end{aligned}
\]
\end{proof}
As a consequence of Lemmas~\ref{h-local} and~\ref{nested}, we obtain the following local integrability result away from the origin.
\begin{lemma}
\label{local-integrability}
Suppose that $u$ satisfies \eqref{class} and \eqref{growth} and \eqref{range} hold. Then $u\in L^{n/(n-2s),\infty}_\loc(B_1\setminus\{0\})$ and 
$bu^p\in L^1_\loc(B_1\setminus\{0\}).$
\end{lemma}
\begin{proof}
For $0<p\le1$, \eqref{range} gives
\[
    \frac1{q}+\frac{p(n-2s)}n<1.
\]
For $p>1$, by \eqref{range}, we have
\[
\begin{aligned}
    \frac1{q}+\frac{p(n-2s)}n=\frac1{q}+p-1+1-\frac{2sp}{n}\le1+\frac{2s}{n}-\frac{2sp}{n}<1.
\end{aligned}
\]
Consequently, in both cases, $pq'<n/(n-2s)$.

Fix $x_0\in B_1\setminus\{0\}$ and choose $r>0$ such that $B_r(x_0)\Subset B_{2r}(x_0)\Subset B_1\setminus\{0\}$. By \eqref{class} and Lemma~\ref{h-local}, we have $h\in L^1(B_{2r}(x_0))$ and 
\[
    (-\Delta)^su=h
    \quad\text{in }\mathcal D'(B_{2r}(x_0)).
\]
Thus, by translation, applying \eqref{estimate for Z}
from Lemma~\ref{nested} with $R=2r$ and
$d\lambda(y)=h(x_0+y)\,dy$, we obtain
\[
\begin{aligned}
    \|u\|_{L^{n/(n-2s),\infty}(B_r(x_0))}
    \le C
    \left(\|u\|_{\Ltail(\R^n)}
    +\|h\|_{L^1(B_{2r}(x_0))}\right)<\infty.
\end{aligned}
\]
Since $x_0$ is arbitrary, a finite covering argument yields $u\in L^{n/(n-2s),\infty}_\loc(B_1\setminus\{0\})$. 

Since $pq'<n/(n-2s)$, we obtain
\[
    u^p\in L^{\frac{n}{p(n-2s)},\infty}_\loc(B_1\setminus\{0\})
    \subset L^{q'}_\loc(B_1\setminus\{0\}).
\]
Hence, H\"older's inequality yields
$bu^p\in L^1_\loc(B_1\setminus\{0\})$.
\end{proof}
\subsection{A Kato-Type Inequality}\label{sec:comp1}
To compensate for the additive term $A$ in Lemma~\ref{lem:localization}, set
\begin{equation}\label{define-W}
    P(x):=\int_{B_{1/2}}\Phi(x-y)A(y)\,dy,\qquad W:=1+v+P.
\end{equation}
Since $A\ge0$ and $\Phi\ge0$, we have $W\ge1+v$ a.e.\ in $\R^n$. Applying \eqref{weak-P} from Lemma \ref{nested} with $d\lambda(y)=A(y)\,dy$ on $B_{1/2}$, we obtain
\begin{equation}\label{Estimate for W}
\begin{aligned}
    \|W\|_{\Ltail(\R^n)}+\int_{B_{1/2}}W(x)\,dx
    \le &C\bigl(1+\|v\|_{L^1(\R^n)}+\|A\|_{L^1(B_{1/2})}\bigr)\\
    \le &C\bigl(1+\|u\|_{\Ltail(\R^n)}+\|a\|_{L^1(B_{1/2})}\bigr).
\end{aligned}
\end{equation}
Moreover, \eqref{fundamental} gives $(-\Delta)^sP=A$ in $\mathcal D'(B_{1/2})$. Combining this with Lemma~\ref{lem:localization}, we obtain
\begin{equation}\label{eq:v-W}
    (-\Delta)^sW=k+A\ge-bv^p
    \quad\text{in }\mathcal D'(B_{1/2}\setminus\{0\}).
\end{equation}

\begin{lemma}\label{chain}
Let $O\subset\R^n$ be open. Suppose that $X\in\Ltail(\R^n)$, $X\ge1$ a.e.\ in $\R^n$ and $0\le g\in L^1_{\mathrm{loc}}(O)$.
If 
\begin{equation}\label{eq:X}
    (-\Delta)^sX\ge -g\quad\text{in }\mathcal D'(O),
\end{equation}
then for every $0<\tau\le1$,
\begin{equation}\label{eq:Xt}
    (-\Delta)^s(X^\tau)\ge-\tau X^{\tau-1}g\quad\text{in }\mathcal D'(O).
\end{equation}
\end{lemma}

\begin{proof}
Fix $0\le\psi\in C_c^\infty(O)$ and set $K:=\operatorname{supp}\psi$. For $\delta>0$ small enough that $K+\overline{B_{\delta}}\subset O$, let $\rho_{\delta}$ be a standard nonnegative mollifier supported in $B_{\delta}$. Define
\[
    X_{\delta}:=\rho_{\delta}*X \quad\text{in }\R^n,
    \qquad g_{\delta}:=\rho_{\delta}*g \quad\text{on }K.
\]
Convolving \eqref{eq:X} with $\rho_{\delta}$ gives for every $x\in K$,
\[
    (-\Delta)^sX_{\delta}(x)\ge-g_{\delta}(x).
\]

Since $X_{\delta}\ge1$, the concavity of $t\mapsto t^\tau$ gives
\begin{equation}\label{Kato-1}
    X_{\delta}(x)^\tau-X_{\delta}(y)^\tau\ge \tau X_{\delta}(x)^{\tau-1}\bigl(X_{\delta}(x)-X_{\delta}(y)\bigr).
\end{equation}
Integrating \eqref{Kato-1} over $|x-y|>\varepsilon$ and passing to the principal value (cf.~\cite[(1.1)]{CM}), we obtain
\begin{equation}\label{Kato-test}
    (-\Delta)^s(X_{\delta}^\tau)\ge \tau X_{\delta}^{\tau-1}(-\Delta)^sX_{\delta}\ge -\tau X_{\delta}^{\tau-1}g_{\delta}\quad\text{on }K.
\end{equation}

By the approximation property of mollifiers,
\[
    \|X_{\delta}^\tau-X^\tau\|_{\Ltail(\R^n)}\le \|X_{\delta}-X\|_{\Ltail(\R^n)}\longrightarrow0\qquad\text{as }\delta\to0.
\]
We also have $g_{\delta}\to g$ in $L^1(K)$ and $X_{\delta}\to X$ a.e.\ in $K$.
Since $0<X_{\delta}^{\tau-1}\le1$, dominated convergence gives
\[
    \|X_{\delta}^{\tau-1}g_{\delta}-X^{\tau-1}g\|_{L^1(K)}
    \le \|g_{\delta}-g\|_{L^1(K)}
    +\int_K g\,|X_{\delta}^{\tau-1}-X^{\tau-1}|\,dx
    \longrightarrow0.
\]
Testing \eqref{Kato-test} with $\psi$ and passing to the limit as $\delta\to0$, we obtain
\begin{equation}
    \int_{\R^n}X^\tau(-\Delta)^s\psi\,dx\ge -\tau\int_O X^{\tau-1}g\psi\,dx.
\end{equation}
This proves \eqref{eq:Xt}.
\end{proof}

\section{The Kato–Bôcher Iteration}\label{sec:iteration}

Starting from an $L^r(B_R)$ bound for $W$, we apply the concave composition inequality to $W^{1-\theta+r/d'}$. This choice of power allows us to control the negative source term by H\"older's inequality. After compensating for this term, we use the B\^ocher theorem and the local weak endpoint estimate to obtain an $L^\ell(B_{R'})$ bound for $W$ whenever $0<R'<R$ and
\begin{equation}\label{ell}
    1\le\ell<\frac{n}{n-2s}\left(1-\theta+\frac{r}{d'}\right).
\end{equation}

\begin{lemma}[One-step Kato--B\^ocher iteration]\label{one-step}
Let $0<R'<R$, $0<\theta\le1$, and $1<d\le\infty$, and let $d'$ be the conjugate exponent of $d$. For $v,W$ defined by \eqref{define-v} and \eqref{define-W}, suppose that $0\le c\in L^{d}(B_R)$, $cv^{\theta}\in L^{1}_{loc}(B_{R}\setminus\{0\})$ and
\begin{equation}
    (-\Delta)^sW\ge-cv^\theta
    \quad\text{in }\mathcal D'(B_R\setminus\{0\}),
\end{equation}
with $W\in L^{r}(B_{R})$ for some $1\le r<\theta d'$. Then for every $\ell$ satisfying \eqref{ell}, we have
\begin{equation}\label{one-step-bound}
    \int_{B_{R'}}W(x)^\ell\,dx
    \le C,
\end{equation}
where $C$ depends only on $n,s,\theta,d,r,\ell,R,R',\|W\|_{L^{r}(B_{R})},\|W\|_{\Ltail(\R^n)}$ and $\|c\|_{L^{d}(B_R)}$.
\end{lemma}

\begin{proof}
Since $1\le r<\theta d'$ and $0<\theta\le1$, we have
\[
    0<1-\theta+\frac{r}{d'}<1.
\]
Set $F:=cW^{r/d'}$ on $B_R$. 
For every ball $B\subseteq B_R$, H\"older's inequality gives
\begin{equation}\label{one-step-holder}
    \int_B F\,dx
    \le \|c\|_{L^{d}(B)}\|W\|_{L^r(B)}^{r/d'}.
\end{equation}
Taking $B=B_R$ in \eqref{one-step-holder}, we obtain
$\|F\|_{L^1(B_R)}\le C$. 
Applying Lemma \ref{chain} to $W$ with exponent $\tau=1-\theta+r/d'$ and using $0\le v\le W$, we obtain
\begin{equation}\label{W-power}
    \begin{aligned}
    (-\Delta)^s\bigl(W^{1-\theta+r/d'}\bigr)
    \ge -\left(1-\theta+\frac{r}{d'}\right)
          W^{-\theta+r/d'}cv^\theta
    \ge -F
    \quad\text{in }\mathcal D'(B_R\setminus\{0\}).
\end{aligned}
\end{equation}

Define $w:=W^{1-\theta+r/d'}$ and
\begin{equation}\label{Z-define}
    Z(x):=w(x)+\int_{B_R}\Phi(x-y)F(y)\,dy.
\end{equation}
Since $w\le W$, \eqref{weak-P} from Lemma \ref{nested} gives
\begin{equation}\label{Z-tail}
    \|Z\|_{\Ltail(\R^n)}\le \|W\|_{\Ltail(\R^n)}+C\|F\|_{L^1(B_R)}\le C.
\end{equation}
By \eqref{fundamental} and \eqref{W-power},
\begin{equation}\label{Z-Laplace}
    (-\Delta)^sZ=(-\Delta)^s w+F
    \ge0\quad\text{in }\mathcal D'(B_R\setminus\{0\}).
\end{equation}
The positive extension theorem \cite[Theorem~1.3]{LLWX} implies that
\begin{equation}\label{Z-equation}
    (-\Delta)^sZ=\nu,
\end{equation}
where $\nu$ is a nonnegative Radon measure in $B_R$. Applying Corollary~\ref{rem:local-mass-bound} with radii $R'<(R+R')/2<R$, we obtain
\[
    \bigl\|w\bigr\|_{L^{n/(n-2s),\infty}(B_{R'})}\le \|Z\|_{L^{n/(n-2s),\infty}(B_{R'})}\le C.
\]
Consequently, 
\[
    \|W\|_{L^{\frac{n}{n-2s}(1-\theta+r/d'),\infty}(B_{R'})}
    \le C.
\]
Thus,
\[
    \|W\|_{L^\ell(B_{R'})}
    \le C\|W\|_{L^{\frac{n}{n-2s}(1-\theta+r/d'),\infty}(B_{R'})}
    \le C.
\]
This proves \eqref{one-step-bound}.
\end{proof}

Under \eqref{q-theta}, there exists $\gamma>1$ such that Lemma~\ref{one-step} applies with $\ell=\min\{\gamma r,\theta d'\}$ for every $1\le r<\theta d'$. Thus, when $\theta d'>1$, we can start from the local $L^1$ bound for $W$ and reach $\theta d'$ in finitely many steps on successively smaller balls. 

\begin{lemma}[Kato--B\^ocher iteration]\label{iteration}
Let $0<\theta\le1$ and $1<d\le\infty$, and let $d'$ be the conjugate exponent of $d$. Assume that
\begin{equation}\label{q-theta}
    \frac1{d}+\frac{\theta(n-2s)}n<1.
\end{equation}
Suppose that $0\le c\in L^{d}(B_{1/4})$ and that the functions $v,W$ defined by \eqref{define-v} and \eqref{define-W} satisfy 
\begin{equation}
  (-\Delta)^s W\ge -cv^\theta
    \quad\text{in }\mathcal D'(B_{1/4}\setminus\{0\}).  
\end{equation}
Then
\begin{equation}\label{3.2-3}
    \int_{B_{3/16}}\bigl(W^{\theta d'}+cv^\theta\bigr)\,dx\le C,
\end{equation}
where $C$ depends only on $n,s,\theta,d,\|W\|_{\Ltail(\R^n)}$ and $\|c\|_{L^{d}(B_{1/4})}$.
\end{lemma}

\begin{proof}
If $\theta d'\le1$, since $W\ge1$, we have
\begin{equation}\label{3.2-4}
    \int_{B_{1/4}}W(x)^{\theta d'}\,dx\le\int_{B_{1/4}}W(x)\,dx\le C\|W\|_{\Ltail(\R^n)}
\end{equation}
Suppose now that $\theta d'>1$. Since \eqref{q-theta} gives $\theta d'<\frac{n}{n-2s},$ we may fix
\begin{equation}
    \gamma:=\frac12\left(1+
    \frac{n}{(n-2s)\theta d'}\right).
\end{equation}
For every $1\le r<\theta d'$, we have
\[
\begin{aligned}
    \gamma r
    <\frac{nr}{(n-2s)\theta d'}=\frac{n}{n-2s}
    \left(1-\theta+\frac{r}{d'}\right)
    -\frac{n}{n-2s}(1-\theta)
    \left(1-\frac{r}{\theta d'}\right)\le\frac{n}{n-2s}
    \left(1-\theta+\frac{r}{d'}\right).
\end{aligned}
\]
Lemma~\ref{one-step} therefore applies with any $r<\ell\le\gamma r$.

Let $N$ be the smallest positive integer such that
$\gamma^N\ge\theta d'$, and set
\[
    r_j:=\min\{\gamma^j,\theta d'\},
    \qquad R_j:=\frac14-\frac{j}{16N},
    \qquad j=0,\ldots,N.
\]
We start with $r_0=1$ and $R_0=1/4$. For $j=0,1,\ldots,N-1$, we have $r_j<\theta d'$ and $r_j<r_{j+1}\le\gamma r_j$.
Thus, we apply Lemma \ref{one-step} on $B_{R_{j+1}}\Subset B_{R_j}$ with exponents $r_j,r_{j+1}$. Since $r_N=\theta d'$ and $R_N=3/16$, finite induction gives
\begin{equation}\label{3.2-1}
    \int_{B_{3/16}}W(x)^{\theta d'}\,dx\le C.
\end{equation}

Finally, since $v\le W$, H\"older's inequality gives
\begin{equation}\label{3.2-2}
    \int_{B_{3/16}}c(x)v(x)^\theta\,dx
    \le \|c\|_{L^{d}(B_{1/4})}
       \left(\int_{B_{3/16}}W(x)^{\theta d'}\,dx\right)^{1/d'}
    \le C.
\end{equation}
Hence, combining \eqref{3.2-4}, \eqref{3.2-1} and \eqref{3.2-2}, we get \eqref{3.2-3}.
\end{proof}

\section{An $L^1$ Estimate for $bu^p$}\label{sec:gain}
\subsection{A Decay Estimate}\label{sec:mass}

Suppose that $p>1$ and $1/q+p-1=2s/n$. By H\"older's inequality and \eqref{v-L1}, we obtain
\begin{equation}\label{eq:V-critical}
    \|bv^{p-1}\|_{L^{n/(2s)}(B_{1/2})}
    \le \|b\|_{L^{q}(B_{1/2})}
       \|v\|_{L^1(B_{1/2})}^{p-1}\le C.
\end{equation}
At this exponent, the strict inequality \eqref{q-theta} required for the linear case of Lemma~\ref{iteration} fails. To improve the integrability of $W$, we first estimate its mass on balls with arbitrary centers. By \eqref{define-W} and \eqref{eq:v-W}, the following lemma applies to $U=W$ and $g=bv^p$ on comparison balls away from the origin, since $g/W\le bv^{p-1}$.

Whenever the integral is absolutely convergent, write
\[
    \E(v,w):=\frac{c_{n,s}}2
    \iint_{\R^n\times\R^n}
    \frac{(v(x)-v(y))(w(x)-w(y))}{|x-y|^{n+2s}}\,dx\,dy.
\]

\begin{lemma}\label{twoBalls}
Let $U\in\Ltail(\R^n)$ with $U\ge c>0$ a.e.\ in $\R^n$.
Let $E=B_{\kappa r}(y)$, where $r,\kappa>0$, and suppose that
\[
    2E:=B_{2\kappa r}(y)
    \Subset B_{Kr}(z)\setminus\overline{B_r(z)}
    \qquad\text{for some }K>1.
\]
Assume that $(-\Delta)^sU\ge-g$ in distributions in a neighborhood
of $\overline{2E}$, where $g\ge0$ is locally integrable and
$\|g/U\|_{L^{n/(2s)}(2E)}\le N$. Then
\begin{equation}\label{2.6-main-ineq}
    \int_{B_r(z)}U(x)\,dx\le C\int_E U(x)\,dx,
\end{equation}
where $C$ depends only on $n,s,K,\kappa,N$.
\end{lemma}

\begin{proof}
Choose a scaled cutoff $\zeta\in C_c^\infty(2E)$ with $0\le\zeta\le1$ and $\zeta=1$ on $E$. Let $\rho\in C_c^\infty(B_1)$ be nonnegative with $\int_{\R^n}\rho\,dx=1$, and set $\rho_j(x):=j^n\rho(jx)$. We define $U_j:=\rho_j*U$ on $\R^n$. For all sufficiently large $j$ satisfying
\[
    \frac1j<\operatorname{dist}(\operatorname{supp}\zeta,\partial(2E)),
\]
define $g_j:=\rho_j*(g\one_{2E})$ on $2E$. Then we have
\[
    U_j\ge c \quad\text{in }\R^n,
    \qquad (-\Delta)^sU_j\ge-g_j
    \quad\text{on }\operatorname{supp}\zeta.
\]

Applying \cite[Proposition~2.3]{FS} with $p=2$, weight $U_j$, and test function $\zeta$, we obtain 
\begin{equation}\label{2.6-b1}
\begin{aligned}
    \E(\zeta,\zeta)+\int_{2E}\frac{g_j}{U_j}\,\zeta^2\,dx
    &\ge \E(\zeta,\zeta)
       -\int_{2E}\frac{(-\Delta)^sU_j}{U_j}\,\zeta^2\,dx\\
    &=\frac{c_{n,s}}2\iint_{\R^n\times\R^n}
      \frac{U_j(x)U_j(x')}{|x-x'|^{n+2s}}
      \left(\frac{\zeta(x)}{U_j(x)}
           -\frac{\zeta(x')}{U_j(x')}\right)^2\,dx'\,dx\\
    &\ge\frac{c_{n,s}}2\int_E\int_{B_r(z)}
      \frac{U_j(x)U_j(x')}{|x-x'|^{n+2s}}
      \left(\frac{\zeta(x)}{U_j(x)}
           -\frac{\zeta(x')}{U_j(x')}\right)^2\,dx'\,dx:=I_{j}\\
\end{aligned}
\end{equation}
Since $\zeta=1$ on $E$ and $\zeta=0$ on $B_r(z)$, we have
\begin{equation}
\begin{aligned}
    I_{j}&=\frac{c_{n,s}}2\int_E\int_{B_r(z)}
      \frac{U_j(x')}{U_j(x)|x-x'|^{n+2s}}\,dx'\,dx\ge Cr^{-n-2s}\int_{B_r(z)}U_{j}(x)\,dx\int_E\frac{dx}{U_{j}(x)}.
    \end{aligned}
\end{equation}
Since $U_j\to U$ in $L^1(B_r(z))$, $U_j^{-1}\to U^{-1}$ a.e. on $E$ with $U_j^{-1}\le c^{-1}$, we have
\begin{equation}\label{limits-Ij-4.1}
    \liminf_{j\to\infty}I_j
    \ge Cr^{-n-2s}
       \left(\int_{B_r(z)}U(x')\,dx'\right)
       \left(\int_E\frac{dx}{U(x)}\right),
\end{equation}
Moreover, since $g_j\to g$ in $L^1(\operatorname{supp}\zeta)$, we have
\begin{equation}\label{2.6-g1}
    \begin{aligned}
    \left|\int_{2E}\frac{g_j}{U_j}\zeta^2\,dx
         -\int_{2E}\frac{g}{U}\zeta^2\,dx\right|
    &\le c^{-1}\|g_j-g\|_{L^1(\operatorname{supp}\zeta)}
       +\int_{\operatorname{supp}\zeta}
          g\,|U_j^{-1}-U^{-1}|\,dx
    \longrightarrow0,
\end{aligned}
\end{equation}
Taking the lower limit in (\ref{2.6-b1}) and using \eqref{limits-Ij-4.1} and (\ref{2.6-g1}), we obtain
\begin{equation}\label{2.6-c1}
    \begin{aligned}
    r^{-n-2s}
       \left(\int_{B_r(z)}U(x)\,dx\right)
       \left(\int_E\frac{dx}{U(x)}\right)
    &\le C\lim_{j\to\infty}
       \left(\E(\zeta,\zeta)+\int_{2E}\frac{g_j}{U_j}\zeta^2\,dx\right)\\
    &=C\left(\E(\zeta,\zeta)+\int_{2E}\frac{g}{U}\zeta^2\,dx\right)\\
    &\le C\left(\E(\zeta,\zeta)
             +N\|\zeta^2\|_{L^{n/(n-2s)}(2E)}\right)\\
     &\le C(1+N)r^{n-2s}.
\end{aligned}
\end{equation}
By Cauchy--Schwarz inequality, we have
\begin{equation}\label{4.1-A}
    Cr^{2n}
    =|E|^2
    \le \left(\int_E U(x)\,dx\right)
        \left(\int_E\frac{dx}{U(x)}\right).
\end{equation}
Combining \eqref{4.1-A} with \eqref{2.6-c1}, we obtain \eqref{2.6-main-ineq}.
\end{proof}
Iterating Lemma \ref{twoBalls}, we obtain the following decay estimate.
\begin{corollary}\label{cor:mass-decay}
Let $U\in\Ltail(\R^n)$ with $U\ge c>0$ a.e.\ in $\R^n$. Fix $z\in\R^n$, $R>0$, $K>1$, $\kappa>0$, and $N\ge0$. Suppose that for every $0<\rho\le R/K$ there exists a ball $E_\rho=B_{\kappa\rho}(y_\rho)$ satisfying the hypotheses of Lemma~\ref{twoBalls} at scale $\rho$ with the same $z,K,\kappa,N$.
Then for all $0<r\le R$,
\begin{equation}\label{reverse}
    \int_{B_r(z)}U(x)\,dx
    \le C\left(\frac rR\right)^\varepsilon
       \int_{B_R(z)}U(x)\,dx,
\end{equation}
where $C$ and $\varepsilon>0$ depend only on $n,s,K,\kappa,N$.
\end{corollary}
\begin{proof}
For each $0<\rho\le R/K$, using Lemma~\ref{twoBalls} and $E_\rho\subset B_{K\rho}(z)\setminus B_\rho(z)$, we obtain
\begin{equation}
    \int_{B_\rho(z)}U(x)\,dx\le C\int_{E_\rho}U(x)\,dx\le C\left(\int_{B_{K\rho}(z)}U(x)\,dx-\int_{B_\rho(z)}U(x)\,dx\right).
\end{equation}
Hence, for $0<\theta=C/(1+C)<1$, we have
\begin{equation}\label{2.6-estimate-rho}
    \int_{B_\rho(z)}U(x)\,dx
    \le \theta\int_{B_{K\rho}(z)}U(x)\,dx.
\end{equation}
Fix $0<r\le R$ and set $j=\lfloor\log_K(R/r)\rfloor,\varepsilon=-\log\theta/\log K>0$. Then we may iterate \eqref{2.6-estimate-rho} $j$ times
to obtain
\[
    \int_{B_r(z)}U(x)\,dx\leq \theta^{j}\int_{B_{K^{j}r}(z)}U(x)\,dx\le C(r/R)^\varepsilon \int_{B_R(z)}U(x)\,dx,
\]
which proves \eqref{reverse}.
\end{proof}

Together with \eqref{define-W}, \eqref{eq:v-W} and \eqref{eq:V-critical}, we get
\[
    \left\|\frac{bv^{p}}{W}\right\|_{L^{n/(2s)}(B_{1/2})}\le \|bv^{p-1}\|_{L^{n/(2s)}(B_{1/2})}\le C.
\]

Fix $z\in B_{3/8}$ and take $(R,K,\kappa)=(1/8,4,1/4)$.  For $0<\rho\le1/32$, let $y_\rho=z+2\rho z/|z|$ if $z\ne0$ and $y_\rho=2\rho e_1$ otherwise. Then $|y_\rho-z|=2\rho$ and $|y_\rho|=|z|+2\rho$. Since $4\rho\le1/8$, we have, for $E_\rho:=B_{\rho/4}(y_\rho)$,
\begin{equation}
    2E_\rho\Subset B_{4\rho}(z)\setminus\bigl(\overline{B_\rho(z)}\cup\{0\}\bigr)\subset B_{1/2}\setminus\{0\}.
\end{equation}

We apply Corollary~\ref{cor:mass-decay} with $U=W, g=bv^p$ and $(R,K,\kappa)=(1/8,4,1/4)$.
Combining \eqref{reverse} with
\eqref{Estimate for W}, we obtain, for some $\varepsilon>0$ and all $z\in B_{3/8},\ 0<r\le1/8$,
\begin{equation}\label{allcenters}
    \int_{B_r(z)}W(x)\,dx\le C(8r)^\varepsilon\int_{B_{1/8}(z)}W(x)\,dx\le Cr^\varepsilon.
\end{equation}
Since $0<r<1$, estimate~\eqref{allcenters} holds with any smaller $\varepsilon$. We may therefore assume throughout the following proof that $0<\varepsilon<n$.

\subsection{Higher Integrability in the Critical Case}\label{sec:critseed}
Assume $p>1$ and $1/q+p-1=2s/n$, with $q'=1$ if $q=\infty$.
If $W\in L^r(B_R)$ on a ball $B_R\subset B_{1/2}$, H\"older's
inequality gives $bW^{r/q'}\in L^1(B_R)$. For $1\le r\le pq'$,
the corresponding concave power is $1-p+r/q'$, and the weak
potential estimate gives the exponent
\begin{equation}\label{exponent-4.3-A}
    \frac{n}{n-2s}\left(1-p+\frac{r}{q'}\right)
    =r+\frac{n(p-1)}{n-2s}(r-1)
\end{equation}
for $W$ on smaller balls. Since \eqref{exponent-4.3-A} is exactly $1$ at $r=1$, we use \eqref{allcenters} to obtain a strict gain.

\begin{proposition}
\label{criticalSeed}
Let $W$ be defined by \eqref{define-W} satisfying \eqref{eq:v-W}. If $p>1$ and $1/q+p-1=2s/n$, then
\begin{equation}\label{seed}
    \|W\|_{L^{1+\delta}(B_{1/4})}\le C
\end{equation}
for some $\delta>0$ and $C>0$ depending only on $n,s,p,q, \|a\|_{L^1(B_1)}, \|b\|_{L^{q}(B_1)}$ and $\|u\|_{\Ltail(\R^n)}$.
\end{proposition}

\begin{proof}
\emph{Step 1. Decay of the Total Variation.}

The critical relation gives
\begin{equation}\label{ballArithmetic}
    p-\frac{2s}{n}=\frac{1}{q'}.
\end{equation}
Set $w=W^{(n-2s)/n}$ and $F=\frac{n-2s}{n}\,bW^{1/q'}$. Since $bv^p\in L^1_\loc(B_{1/2}\setminus\{0\})$ by Lemma~\ref{local-integrability}, we may apply Lemma~\ref{chain} to \eqref{eq:v-W} with $X=W$ and $g=bv^p$, we get
\[
 (-\Delta)^s w\ge-\frac{n-2s}{n}W^{-2s/n}bv^p
 \ge-\frac{n-2s}{n}bW^{p-2s/n}=-F
 \quad\text{in }\mathcal D'(B_{1/2}\setminus\{0\}).
\]
By H\"older's inequality and \eqref{Estimate for W},
\[
 \|F\|_{L^1(B_{1/2})}\le
 \frac{n-2s}{n}\|b\|_{L^{q}(B_{1/2})}
 \|W\|_{L^1(B_{1/2})}^{1/q'}\le C.
\]
Define $Z=w+\Phi*(F\one_{B_{1/2}})$ as in \eqref{Z-define}. Since $0\le w\le W$, \eqref{weak-P} gives $\|Z\|_{\Ltail(\R^n)}\le C$. By \eqref{fundamental}, $(-\Delta)^s Z\ge0$ in the punctured ball. As $Z\ge0$ on $\R^n$, the theorem \cite[Theorem~1.3]{LLWX} applied to $Z$ gives
\begin{equation}\label{w1-equation}
    (-\Delta)^s w=\nu-F\,dx~\text{ in }\mathcal{D'}(B_{1/2}),
\end{equation}
where $\nu$ is a nonnegative Radon measure in $B_{1/2}$.

We next estimate the total variation of $(-\Delta)^s w$ on small balls. Fix $z\in B_{3/8}$ and $0<r\le1/16$, so that
$B_{2r}(z)\Subset B_{1/2}$. Let $Z_{2r,z}$ be given by \eqref{Z-define} with $R=1/2$ and $F\one_{B_{2r}(z)}$ in place of $F$. Then $0\le Z_{2r,z}\le Z$ a.e.\ on $\R^n$, and \eqref{fundamental} gives
\begin{equation}\label{Z2r-r-equation}
    (-\Delta)^s Z_{2r,z}=(-\Delta)^s w+F\,dx=\nu
    \quad\text{in }B_{2r}(z).
\end{equation}
By translation, we apply \eqref{eq:cutoff-pairing} to $Z_{2r,z}$ with center $z$, $R=r$ and $S=2r$. Since $(Z_{2r,z})_-=0$, we obtain
\begin{equation}\label{nu-estimate}
    \nu(B_r(z))\le Cr^{-2s}\|Z_{2r,z}\|_{L^1(B_{2r}(z))}.
\end{equation}
Taking $S_0=B_{2r}(z)$ and $\,d\lambda=F\one_{B_{2r}(z)}\,dx$ in \eqref{estimate-P} gives
\begin{equation}\label{Z2r-r}
    \|Z_{2r,z}-w\|_{L^1(B_{2r}(z))}\le Cr^{2s}\|F\|_{L^1(B_{2r}(z))}.
\end{equation}
Together with \eqref{nu-estimate} and \eqref{Z2r-r}, we get
\begin{equation}\label{nuBr}
    \nu(B_r(z))\le Cr^{-2s}\|w\|_{L^1(B_{2r}(z))}+C\|F\|_{L^1(B_{2r}(z))}.
\end{equation}
By H\"older's inequality and \eqref{allcenters},
\begin{equation}\label{W-1term}
    r^{-2s}\|w\|_{L^1(B_{2r}(z))}
    \le r^{-2s}|B_{2r}(z)|^{2s/n}
       \|W\|_{L^1(B_{2r}(z))}^{(n-2s)/n}
    \le C\|W\|_{L^1(B_{2r}(z))}^{(n-2s)/n}\leq Cr^{\varepsilon(n-2s)/n}.
\end{equation}
Moreover, we apply \eqref{one-step-holder} and \eqref{allcenters} to obtain
\begin{equation}\label{W-2term}
    \|F\|_{L^1(B_{2r}(z))}
    \le \frac{n-2s}{n}\|b\|_{L^{q}(B_{2r}(z))}
         \|W\|_{L^1(B_{2r}(z))}^{1/q'}
    \le Cr^{\varepsilon/q'}.
\end{equation}
Then together with \eqref{ballArithmetic}, \eqref{Z2r-r-equation}, \eqref{nuBr}-\eqref{W-2term}, we obtain that for any $z\in B_{3/8}$ and $0<r\le1/16$,
\begin{equation}\label{variation}
\begin{aligned}
    |(-\Delta)^s w|(B_r(z))
    &\le \nu(B_r(z))+\|F\|_{L^1(B_r(z))}
     \le Cr^{\varepsilon(n-2s)/n},
\end{aligned}
\end{equation}

\smallskip
\noindent\emph{Step 2. Higher Integrability.}
Let $\lambda=\one_{B_{5/16}}(-\Delta)^s w$. Taking $R=5/16$ and $S=1/2$ in \eqref{cutoff-2} and using \eqref{Z-tail}, we obtain $\nu(B_{5/16})\le C.$ Hence,
\begin{equation}\label{lambda-5/16}
    |\lambda|(B_{5/16})
    \le \nu(B_{5/16})+\|F\|_{L^1(B_{5/16})}\le C.
\end{equation}
By taking $w$ in place of $Z$, with $r=1/4$ and $R=5/16$ in Lemma \ref{nested}, the estimate
\eqref{estimate M} gives
\begin{equation}\label{H-infty}
    \|H\|_{L^\infty(B_{1/4})}\le C,
\end{equation}
where $H=w-P_\lambda$ and $P_\lambda$ is defined as \eqref{define-P} with $R=5/16$.

For $j\ge4$, set $\rho_j=2^{-j}$ and for all $x\in B_{1/4}$, define
\[
    P_j(x):=\int_{\{\rho_j/2\le |x-y|<\rho_j\}}
           \Phi(x-y)\,d|\lambda|(y).
\]
Taking $z=x$ and $r=\rho_j$ in \eqref{variation} gives
\begin{equation}\label{Pj-infty}
    P_j(x)\le C\rho_j^{2s-n}|\lambda|(B_{\rho_j}(x))\le C\rho_j^{(\varepsilon/n-1)(n-2s)}.
\end{equation}
By Tonelli's theorem,
\begin{equation}\label{Pj-1}
  \begin{aligned}
    \|P_j\|_{L^1(B_{1/4})}
    &= \int_{B_{1/4}}
       \int_{B_{5/16}\cap\{y:\,\rho_j/2\le |x-y|<\rho_j\}}
       \Phi(x-y)\,d|\lambda|(y)\,dx\\
    &= \int_{B_{5/16}}
       \int_{B_{1/4}\cap\{x:\,\rho_j/2\le |x-y|<\rho_j\}}
       \Phi(x-y)\,dx\,d|\lambda|(y)\\
    &\le \int_{B_{5/16}}\int_{B_{\rho_j}(y)}
       \Phi(x-y)\,dx\,d|\lambda|(y)
    = |\lambda|(B_{5/16})\int_{B_{\rho_j}}\Phi(\xi)\,d\xi
     \le C\rho_j^{2s}.
\end{aligned} 
\end{equation}

\smallskip
Interpolating between (4.26) and (4.27), we obtain, for every $t>1$, every $t>1$, \eqref{Pj-infty} and \eqref{Pj-1} give
\begin{equation}\label{Pj-t}
    \begin{aligned}
    \|P_j\|_{L^t(B_{1/4})}
    \le \|P_j\|_{L^1(B_{1/4})}^{1/t}
         \|P_j\|_{L^\infty(B_{1/4})}^{1-1/t}
    \le C\rho_j^{[2s-(n-2s)(1-\varepsilon/n)(t-1)]/t}.
\end{aligned}
\end{equation}
For
\[
    t=\frac{n}{n-2s}+\frac{s\varepsilon}{(n-2s)(n-\varepsilon)}>\frac{n}{n-2s}.
\]
we have
\[
    \frac{2s-(n-2s)(1-\varepsilon/n)(t-1)}{t}
    =\frac{s\varepsilon}{nt}.
\]
Since $\rho_j=2^{-j}$, we obtain
\begin{equation}\label{sumofP}
    \sum_{j=4}^{\infty}\|P_j\|_{L^t(B_{1/4})}\le C\sum_{j=4}^{\infty}2^{-js\varepsilon/(nt)}\le C.
\end{equation}
Moreover, for a.e.\ $x\in B_{1/4}$, since  \eqref{variation} gives $|\lambda|(\{x\})=0$ for $x\in B_{1/4}$ and $\Phi(x-y)\leq C$ for $|x-y|\geq 1/16$, we obtain
\begin{equation}\label{est-P-4.3}
    |P_\lambda(x)|\le \sum_{j=4}^\infty P_j(x)
     +\int_{B_{5/16}\cap\{|x-y|\ge1/16\}}\Phi(x-y)\,d|\lambda|(y)
 \le \sum_{j=4}^\infty P_j(x)+C|\lambda|(B_{5/16}).
\end{equation}
Then combining \eqref{lambda-5/16}, \eqref{H-infty}, \eqref{sumofP} and \eqref{est-P-4.3}, we get
\begin{equation}
    \begin{aligned}
    \|w\|_{L^t(B_{1/4})}&\leq \|H\|_{L^t(B_{1/4})}+\|P_\lambda\|_{L^t(B_{1/4})}\leq C+\sum_{j=4}^{\infty}\|P_j\|_{L^t(B_{1/4})}\leq C
    \end{aligned}
\end{equation}

Set
\[
    \delta=\frac{n-2s}{n}\,t-1=\frac{s\varepsilon}{n(n-\varepsilon)}>0.
\]
Then $W^{1+\delta}=w^t$, which proves \eqref{seed}.
\end{proof}

\subsection{The $L^1$ Estimate}

Now we are ready to establish the $L^1$ estimates for $bv^p$ and $k_-$ near the origin.

\begin{lemma}
\label{lem:negative-part}
Assume \eqref{class}--\eqref{range}, and let $v$ and $k$ be as in Lemma~\ref{lem:localization}. Then
\begin{equation}\label{k-estimate-final}
    \|k_-\|_{L^1(B_{3/16})}
    +\|bv^p\|_{L^1(B_{3/16})}\le C,
\end{equation}
where $C$ depends only on $n,s,p,q,\|u\|_{\Ltail(\R^n)},\|a\|_{L^1(B_1)}$ and $\|b\|_{L^{q}(B_1)}$.
\end{lemma}
\begin{proof}
    For $0<p\le1$,~\eqref{range} gives $q>1$. Hence, choosing $(\theta,d,c)=(p,q,b)$ in Lemma~\ref{iteration}, we obtain
\begin{equation}\label{k-estimate}
     \int_{B_{3/16}}k_-\,dx\le\int_{B_{3/16}}A+bv^p\,dx\le C.
\end{equation}

For $p>1$ and $1/q+p-1<2s/n$, set $\ell$ by
\begin{equation}\label{eq:define-ell}
    \frac1\ell=\frac1{q}+p-1.
\end{equation}
H\"older's inequality and $v\in L^1(\R^n)$ give
\begin{equation}\label{eq:V-Holder}
    \|bv^{p-1}\|_{L^\ell(B_{1/2})}\le\|b\|_{L^{q}(B_{1/2})}\|v\|_{L^1(B_{1/2})}^{p-1}.
\end{equation}
Using Lemma~\ref{iteration} with $(\theta,d,c)=(1,\ell,bv^{p-1})$, we get \eqref{k-estimate}.

For $p>1$ and $1/q+p-1=2s/n$, by \eqref{seed} and $v\le W$, we have
$\|v\|_{L^{1+\delta}(B_{1/4})}\le C$. Define $\ell_\delta$ by
\[
    \frac{1}{\ell_\delta}
    =\frac{1}{q}+\frac{p-1}{1+\delta}
    =\frac{2s}{n}-\frac{(p-1)\delta}{1+\delta}
    <\frac{2s}{n}.
\]
By H\"older's inequality, we have
\[
    \|bv^{p-1}\|_{L^{\ell_\delta}(B_{1/4})}
    \le \|b\|_{L^{q}(B_{1/4})}
       \|v\|_{L^{1+\delta}(B_{1/4})}^{p-1}\le C.
\]
Since $(-\Delta)^s W\ge -bv^{p}$ in
$\mathcal D'(B_{1/4}\setminus\{0\})$ and $\ell_\delta>n/(2s)$,
Lemma~\ref{iteration} with $(\theta,d,c)=(1,\ell_\delta,bv^{p-1})$ yields
\[
    \int_{B_{3/16}}bv^p\,dx\le C.
\]
This proves \eqref{k-estimate}.
\end{proof}

\section{Proofs of the Main Theorems}\label{sec:extension}
\subsection{Distributional Extension}\label{sec:atom}
\begin{proof}[Proof of Theorem~\ref{main}]
By Lemma~\ref{lem:negative-part}, $k_-\in L^1(B_{3/16})$. Set
\[
    Y:=v+\Phi*(k_-\one_{B_{3/16}}).
\]
Then $0\le v\le Y$ a.e.\ in $\R^n$, and applying Lemma \ref{nested} with $d\lambda(y)=k_{-}(y)dy$ gives
\[
    \|Y\|_{\Ltail(\R^n)}
    \le \|v\|_{L^1(\R^n)}+C\|k_-\|_{L^1(B_{3/16})}\le C.
\]
By \eqref{define-k} and \eqref{fundamental},
\[
    (-\Delta)^sY=k+k_-=k_+\ge0
    \quad\text{in }\mathcal D'(B_{3/16}\setminus\{0\}).
\]
The positive extension theorem \cite[Theorem~1.3]{LLWX} therefore
implies that $\nu:=(-\Delta)^sY$ is a nonnegative Radon measure
on $B_{3/16}$.

Set $\mu:=\nu(\{0\})$. Since $\nu=k_+\,dx$ on
$B_{3/16}\setminus\{0\}$, for every $0<\rho<3/16$ we have
\[
    \int_{B_\rho}k_+\,dx
    =\nu(B_\rho\setminus\{0\})\le\nu(B_\rho)<\infty.
\]
Thus $k\in L^1_\loc(B_{3/16})$ and
$\nu=k_+\,dx+\mu\delta_0$ on $B_{3/16}$. By \eqref{fundamental},
\[
    (-\Delta)^sv=\nu-k_-\,dx=k\,dx+\mu\delta_0
    \quad\text{in }\mathcal D'(B_{3/16}).
\]

By Lemma~\ref{lem:localization}, $E\in L^\infty(B_{1/2})$ and $(-\Delta)^s(v-u)=E$ in $\mathcal D'(B_1)$. Hence,
$h=k-E\in L^1_\loc(B_{3/16})$ and
\begin{equation}\label{5.1-A1}
    (-\Delta)^su=h+\mu\delta_0
    \quad\text{in }\mathcal D'(B_{3/16}).
\end{equation}
Together with Lemma~\ref{h-local}, this gives
$h\in L^1_\loc(B_1)$. By \eqref{5.1-A1} and \eqref{class}, we get \eqref{dirac} on $B_1$. For any $\psi\in C_c^\infty(B_1)$ with $\psi(0)=1$,
\[
 \mu=\int_{\R^n}u(x)(-\Delta)^s\psi(x)\,dx-\int_{B_1}h(x)\psi(x)\,dx,
\]
which proves uniqueness.

Finally, fix $0<r<1$ and set
\[
    H_r:=u-\mu\Phi-\Phi*(h\one_{B_r}).
\]
Since $h\in L^1(B_r)$, define $\lambda:=h\,dx+\mu\delta_0$
with $|\lambda|(B_r)=\int_{B_r}|h(x)|\,dx+\mu<\infty.$ Applying \eqref{weak-P} from Lemma \ref{nested} and
\eqref{fundamental} to $\lambda$ with \eqref{dirac}, we obtain
\[
    H_r\in\Ltail(\R^n),\qquad
    (-\Delta)^sH_r=0\quad\text{in }\mathcal D'(B_r).
\]
By the fractional Weyl lemma \cite[arXiv v3, Lemma~4.2]{LLWX},
$H_r\in C^{\infty}(B_{r})$, which gives
\eqref{localrepresentation}.
\end{proof}

\subsection{Integral Asymptotics}\label{sec:integral}
\begin{proof}[Proof of Theorem~\ref{integral}] 
Applying Corollary~\ref{rem:local-mass-bound} to $Y$ with $(r,R,S)=(1/8,5/32,3/16)$ and using $0\le v\le Y$, we obtain
\begin{equation}\label{1.2-bound-1}
    \mu+\int_{B_{5/32}}k_+\,dx
    =\nu(B_{5/32})\le C
\end{equation}
and
\begin{equation}\label{1.2-bound-2}
     \|v\|_{L^{n/(n-2s),\infty}(B_{1/8})}
    \le \|Y\|_{L^{n/(n-2s),\infty}(B_{1/8})}\le C.
\end{equation}
Combining \eqref{1.2-bound-1}, \eqref{1.2-bound-2} with Lemma \ref{lem:negative-part}, we conclude that
\begin{equation}\label{uniweak}
    \|v\|_{L^{n/(n-2s),\infty}(B_{1/8})}+\mu
    +\int_{B_{1/8}}|k|\,dx\le C,
\end{equation}
which implies \eqref{firsttieruniform} by Lemma~\ref{lem:localization}. 

Next, we prove \eqref{end-estimate}. Fix $0<R<1$. Combining \eqref{firsttieruniform} with
Lemma~\ref{local-integrability}, we obtain
$u\in L^{n/(n-2s),\infty}_\loc(B_1)$. Applying \eqref{weak-P-1} from Lemma \ref{nested} with $r=\rho$ and $d\lambda(y)=h(y)\,dy$ on $B_R$ gives for all $0<\rho<R$,
\[
    \|\Phi*(h\one_{B_R})\|_{L^{n/(n-2s),\infty}(B_\rho)}\le C_{n,s}\|h\|_{L^1(B_R)}.
\]
Taking $r=R$ in \eqref{localrepresentation} and using the
quasi-triangle inequality, we obtain, for $0<\rho<R/2$,
\[
    \|u-\mu\Phi\|_{L^{n/(n-2s),\infty}(B_\rho)}
    \le C\|h\|_{L^1(B_R)}+C\rho^{n-2s}\|H_R\|_{L^\infty(B_{R/2})}.
\]
Since $H_R\in C^{\infty}(B_R)$, letting $\rho\downarrow0$ with $R$ fixed yields
\begin{equation}\label{h-right-5.2}
    \limsup_{\rho\to0^{+}}
    \|u-\mu\Phi\|_{L^{n/(n-2s),\infty}(B_\rho)}
    \le C\|h\|_{L^1(B_R)}.
\end{equation}
Since by Theorem~\ref{main}, $h\in L^1_\loc(B_1)$, then $\|h\|_{L^1(B_R)}\to 0$ as $R\to0^{+}$. Hence, we get, as $\rho\to0^{+}$,
\begin{equation}\label{1.3-A}
    \|\rho^{n-2s}u(\rho\,\cdot)-\mu\Phi\|_{L^{n/(n-2s),\infty}(B_1)}
    =\|u-\mu\Phi\|_{L^{n/(n-2s),\infty}(B_\rho)}
    \longrightarrow0,
\end{equation}
which proves \eqref{end-estimate}. For $1\le t<n/(n-2s)$, \eqref{1.3-A} gives
\begin{equation}
     \rho^{n-2s-n/t}\|u-\mu\Phi\|_{L^{t}(B_\rho)}
    =\|\rho^{n-2s}u(\rho\,\cdot)-\mu\Phi\|_{L^{t}(B_1)}\leq C\|u-\mu\Phi\|_{L^{n/(n-2s),\infty}(B_\rho)}
    \longrightarrow0,
\end{equation}
which proves the $L^{t}$ convergence in Theorem~\ref{integral}(3). For $1\le t<n/(n-2s)$, we have
\[
    \|\Phi\|_{L^{t}(B_\rho)}
    =\kappa_{n,s}
     \left(\frac{|S^{n-1}|}{n-t(n-2s)}\right)^{1/t}
     \rho^{n/t-n+2s}.
\]
Since $\mu\ge0$, we have
\[
    \left|\frac{\|u\|_{L^{t}(B_\rho)}}{\|\Phi\|_{L^{t}(B_\rho)}}-\mu\right|
    \le \frac{\|u-\mu\Phi\|_{L^{t}(B_\rho)}}{\|\Phi\|_{L^{t}(B_\rho)}}
    \longrightarrow0,
\]
which proves of \eqref{normatom}.
\end{proof}

\subsection{Pointwise Asymptotics}
\begin{proof}[Proof of Theorem~\ref{profile}]
\emph{Step 1. Regularity Away from the Origin.}

By \eqref{growth} and \eqref{uppergrowth}, for a.e. $x\in B_{1}$, 
\begin{equation}\label{define-h,q0}
    |h|\le a+bu^p.
\end{equation}

Set $O=B_1\setminus\{0\}$. We first prove that $u\in L^\infty_\loc(O)$. By \eqref{range} and $q_{0}>n/(2s)$, we may choose $t>1$ and $0<\alpha<2s$ such that
\[
    \max\left\{
        \frac1{q_0},\,
        \frac1{q}+\frac{(p-1)_+}{t}
    \right\}
    <\frac{\alpha}{n}
    <1-\frac1t
    <\frac{2s}{n}.
\]
Set $w:=1+u$ and $c:=|h|/w$. Since $t<n/(n-2s)$, Theorem~\ref{integral} gives
$w\in L^t_\loc(O)$. Hence, by \eqref{define-h,q0} and H\"older's inequality,
\[
    0\le c\le a+bw^{(p-1)_+}
    \in L^{n/\alpha}_\loc(O).
\]

Fix $x_0\in O$ and choose two concentric balls $B'\Subset B\Subset O$ centered at $x_0$ with $\operatorname{diam}(B)\le1$. Applying \eqref{localrepresentation} with $r<1$ such that
$B\Subset B_r$ and using $\alpha<2s$, we obtain, for a.e.\ $x\in B'$,
\[
    w(x)
    \le C+\kappa_{n,s}
    \int_B\frac{c(y)w(y)}{|x-y|^{n-2s}}\,dy
    \le C+\kappa_{n,s}
    \int_B\frac{c(y)w(y)}{|x-y|^{n-\alpha}}\,dy.
\]
Since $t>n/(n-\alpha)$, by \cite[Corollary~1.1]{Li04}, we have for every $1\le\nu<\infty$, there exists some $\epsilon>0$ with $B_\epsilon(x_0)\Subset B'$ such that $w\in L^\nu(B_{\epsilon}(x_0))$. Since $x_0\in O$ is arbitrary, we conclude that $u\in L^\nu_\loc(O)$ for every $1\le\nu<\infty$. Consequently, \eqref{define-h,q0} yields that for all $\frac{n}{2s}<\beta<q_0$, $h\in L^\beta_\loc(O)$. Lemma~\ref{regularity} therefore gives $u\in L^\infty_\loc(O)$.

Now, by \eqref{define-h,q0}, we obtain that
$h\in L^{q_0}_\loc(O)$. A second application of Lemma~\ref{regularity} yields $u\in C^\gamma_\loc(O)$ for every $0<\gamma<\min\left\{1,2s-\frac{n}{q_0}\right\}$.

Fix $0<r<1$ and $x_0\in B_r\setminus\{0\}$.
Choose $d>0$ such that $B_{2d}(x_0)\Subset B_r\setminus\{0\}$.
For $x\in B_d(x_0)$, H\"older's inequality gives
\begin{equation}\label{Bd-continue}
   \int_{B_{2d}(x_0)}\Phi(x-y)|h(y)|\,dy
    \le \|h\|_{L^{q_0}(B_{2d}(x_0))}
         \|\Phi\|_{L^{q_0'}(B_{3d})}
    \le C d^{2s-n/q_0}\|h\|_{L^{q_0}(B_{2d}(x_0))}. 
\end{equation}
Since $2s-n/q_0>0$, combining \eqref{Bd-continue}
with dominated convergence on $B_r\setminus B_{2d}(x_0)$
shows that both $\Phi*(h\one_{B_r})$ and
$\Phi*(|h|\one_{B_r})$ are finite and continuous
in $B_r\setminus\{0\}$. Hence, \eqref{localrepresentation} holds for all $x\in B_{r}\setminus\{0\}$.

\smallskip
\noindent\emph{Step 2. A Pointwise Estimate.}

Set $R=1/32$ and define
\[
    c:=\frac{|h|}{1+u}\quad\text{in }B_{4R}.
\]
Then $|h|=c(1+u)$ and
\[
    0\le c\le a+b(1+u)^{(p-1)_+}.
\]
By Theorem \ref{integral}, \eqref{firsttieruniform} gives $\|1+u\|_{L^{n/(n-s)}(B_{4R})}\le C$.
For $p>1$, \eqref{range} implies
\[
    \frac1{q}+\frac{(n-s)(p-1)}{n}
    =\frac1{q}+p-1-\frac{s(p-1)}n
    \le\frac{2s}n-\frac{s(p-1)}n<\frac{2s}n.
\]
For $0<p\le1$, we have $c\le a+b$ and $q>\frac{n}{2s}$.
In both cases, we set
\[
    \frac1\ell:=\max\left\{\frac1{q_0},
                 \frac1{q}+\frac{(n-s)(p-1)_+}{n}\right\}
    <\frac{2s}{n},
\]
Since \eqref{firsttieruniform} from theorem \ref{integral} gives $\|1+u\|_{L^{n/(n-s)}(B_{4R})}\le C$, we obtain
\begin{equation}\label{c-estimate}
    \|c\|_{L^\ell(B_{4R})}\le C\left(\|a\|_{L^{q_0}(B_{4R})}+\|b\|_{L^{q}(B_{4R})}\|1+u\|_{L^{n/(n-s)}(B_{4R})}^{(p-1)_+}\right)\le C.
\end{equation}

By \eqref{dirac}, $(-\Delta)^s u=h\,dx+\mu\delta_0$ on $B_{4R}$.
Applying \eqref{estimate M} with $Z=u$ on $B_{3R}\Subset B_{4R}$ and using \eqref{firsttieruniform}, we get
\[
    M:=1+\|H_{4R}\|_{L^\infty(B_{3R})}\le 1+C\left(\|u\|_{\Ltail(\R^n)}+\|h\|_{L^1(B_{4R})}+\mu\right)\le C.
\]
Define
\begin{equation}\label{define-lambda,G}
\lambda:=\mu\delta_0+|h|\one_{B_{4R}}\,dx,\qquad
    G(x):=M+\int_{B_{4R}}\Phi(x-z)\,d\lambda(z).
\end{equation}
By Step~1 and \eqref{localrepresentation},
$1+u(x)\le G(x)<\infty$ for every $x\in B_{3R}\setminus\{0\}$.

Fix $x\in B_{2R}\setminus\{0\}$ and $0<d\le R$.
For every $z\in\R^n$, by H\"older's inequality and \eqref{c-estimate}, we have
\[
\begin{aligned}
    \int_{B_d(x)}\Phi(z-y)c(y)\,dy&=\int_{B_d(x)\cap B_d(z)}\Phi(z-y)c(y)\,dy
    +\int_{B_d(x)\setminus B_d(z)}\Phi(z-y)c(y)\,dy\\
    &\le \|\Phi\|_{L^{\ell'}(B_d)}
        \|c\|_{L^\ell(B_d(x))}
    +\kappa_{n,s}d^{2s-n}\int_{B_d(x)}c(y)\,dy\\
    &\le \left(\|\Phi\|_{L^{\ell'}(B_d)}
        +\kappa_{n,s}d^{2s-n}|B_d|^{1/\ell'}\right)
        \|c\|_{L^\ell(B_d(x))}\le Cd^{2s-n/\ell}.
\end{aligned}
\]
For any three pairwise distinct points $x,y,z$, we have
\begin{equation}\label{3G-1}
    |x-z|^{n-2s}\le C(|x-y|^{n-2s}+|y-z|^{n-2s}).
\end{equation}
Therefore, combining the definition of $\Phi$ with \eqref{3G-1}, we obtain
\begin{equation}\label{3G-2}
    \Phi(x-y)\Phi(y-z)\le C\Phi(x-z)\bigl(\Phi(x-y)+\Phi(y-z)\bigr).
\end{equation}
Hence, by \eqref{3G-2}, we have
\begin{equation}\label{3G-3}
   \begin{aligned}
    &\int_{B_d(x)}\Phi(x-y)c(y)\Phi(y-z)\,dy\\
    &\le C\Phi(x-z)
        \left(\int_{B_d(x)}\Phi(x-y)c(y)\,dy
        +\int_{B_d(x)}\Phi(y-z)c(y)\,dy\right)\le Cd^{2s-n/\ell}\Phi(x-z).
\end{aligned} 
\end{equation}
Since $\lambda(\{x\})=0$ and $B_d(x)\subset B_{3R}$,
it follows from Tonelli's theorem and \eqref{3G-3} that
\begin{equation}\label{Phi-h}
    \begin{aligned}
    \int_{B_d(x)}\Phi(x-y)|h(y)|\,dy
    &\le \int_{B_d(x)}\Phi(x-y)c(y)G(y)\,dy\\
    &= M\int_{B_d(x)}\Phi(x-y)c(y)\,dy\\
    &\quad+\int_{B_{4R}}
        \left(\int_{B_d(x)}
        \Phi(x-y)c(y)\Phi(y-z)\,dy\right)d\lambda(z)\\
    &\le Cd^{2s-n/\ell}
        \left(M+\int_{B_{4R}}\Phi(x-z)\,d\lambda(z)\right)= Cd^{2s-n/\ell}G(x).
\end{aligned}
\end{equation}
As $2s-n/\ell>0$, we can fix $d\in(0,R]$,
so that $C d^{2s-n/\ell}\le1/2$. By \eqref{define-lambda,G} and \eqref{Phi-h}, we have
\begin{equation}\label{G-Phi}
    \begin{aligned}
    G(x)&=M+\mu\Phi(x)
      +\int_{B_d(x)}\Phi(x-y)|h(y)|\,dy
    +\int_{B_{4R}\setminus B_d(x)}
        \Phi(x-y)|h(y)|\,dy\\
    &\le M+\mu\Phi(x)+Cd^{2s-n/\ell}G(x)+\kappa_{n,s}d^{2s-n}
        \int_{B_{4R}\setminus B_d(x)}|h(y)|\,dy\\
    &\le M+\mu\Phi(x)+\frac12G(x)
        +\kappa_{n,s}d^{2s-n}\|h\|_{L^1(B_{4R})}.
\end{aligned}
\end{equation}
Hence, combining \eqref{firsttieruniform} and \eqref{G-Phi},  we obtain that for all $0<|x|<2R$,
\begin{equation}\label{atomicbound}
    0\le u(x)\le C(1+\mu\Phi(x)).
\end{equation}

\smallskip
\noindent\emph{Step 3. Estimate of the Remainder.}

By \eqref{define-h,q0} and \eqref{atomicbound}, for a.e.\ $y\in B_{2R}$,
\[
    |h(y)|\le a(y)+Cb(y)+C\mu^p b(y)|y|^{-p(n-2s)}.
\]
For every $x\in B_R$, H\"older's inequality gives
\begin{equation}\label{estimate-a,b}
    \begin{aligned}
    \int_{B_{2R}}\Phi(x-y)(a(y)+b(y))\,dy&\le \|\Phi\|_{L^{q_0'}(B_{3R})}
        \|a\|_{L^{q_0}(B_{2R})}
        +\|\Phi\|_{L^{q'}(B_{3R})}
        \|b\|_{L^{q}(B_{2R})}\\
    &\le C\left(
        R^{2s-n/q_0}\|a\|_{L^{q_0}(B_{2R})}
        +R^{2s-n/q}\|b\|_{L^{q}(B_{2R})}
        \right)\le C.
\end{aligned}
\end{equation}
Together with \eqref{localrepresentation},
\eqref{atomicbound} and \eqref{estimate-a,b},  we obtain, for $0<|x|<R$,
\begin{equation}\label{eq:difference-u}
    \begin{aligned}
    |u(x)-\mu\Phi(x)|
    &\le M+\int_{B_{2R}}\Phi(x-y)|h(y)|\,dy
        +\int_{B_{4R}\setminus B_{2R}}
            \Phi(x-y)|h(y)|\,dy\\
    &\le C+C\int_{B_{2R}}\Phi(x-y)(a(y)+b(y))\,dy\\
    &\quad+C\mu^p\int_{B_{2R}}
        \Phi(x-y)b(y)|y|^{-p(n-2s)}\,dy+C\kappa_{n,s}R^{2s-n}
        \|h\|_{L^1(B_{4R})}\\
    &\le C+C\mu^p\int_{B_{2R}}
        \frac{b(y)}{|x-y|^{n-2s}|y|^{p(n-2s)}}\,dy.
\end{aligned}
\end{equation}
Set $r=|x|$ and recall that
\[
    \sigma=p(n-2s)+\frac{n}{q}-2s
    =(p+1)(n-2s)-\frac{n}{q'}.
\]
We decompose $B_{2R}$ into four disjoint regions
\[
\begin{aligned}
    \Omega_1&=B_{r/2},\quad
    \Omega_2=B_{r/2}(x),\quad
    \Omega_3=B_{2r}\setminus
        \bigl(B_{r/2}\cup B_{r/2}(x)\bigr)\text{ and }
    \Omega_4=B_{2R}\setminus B_{2r}.
\end{aligned}
\]
Accordingly, we write
\begin{equation}\label{eq:interchange-5.3}
    \int_{B_{2R}}
    \frac{b(y)}{|x-y|^{n-2s}|y|^{p(n-2s)}}\,dy
    =\sum_{i=1}^4 I_i,
\end{equation}
where
\[I_i:=\int_{\Omega_i}
    \frac{b(y)}{|x-y|^{n-2s}|y|^{p(n-2s)}}\,dy.\]

For $y\in\Omega_1$, we have $|x-y|\ge r/2$.
By H\"older's inequality,
\begin{equation}\label{5.3-I1}
    \begin{aligned}
    I_1
    &\le Cr^{-(n-2s)}
        \int_{B_{r/2}}\frac{b(y)}{|y|^{p(n-2s)}}\,dy\le Cr^{-(n-2s)}
        \|b\|_{L^{q}(B_{r/2})}
        \left(\int_{B_{r/2}}
        |y|^{-p(n-2s)q'}\,dy\right)^{1/q'}\\
    &\le Cr^{-(n-2s)+n/q'-p(n-2s)}
     =Cr^{-\sigma}.
\end{aligned}
\end{equation}

For $y\in\Omega_2$, we have $|y|\ge r/2$.
Similarly,
\begin{equation}\label{5.3-I2}
    \begin{aligned}
    I_2
    &\le Cr^{-p(n-2s)}
        \int_{B_{r/2}(x)}
        \frac{b(y)}{|x-y|^{n-2s}}\,dy
    \le Cr^{-p(n-2s)+n/q'-(n-2s)}
     =Cr^{-\sigma}.
\end{aligned}
\end{equation}

For $y\in\Omega_3$, we have
$|x-y|\ge r/2$ and $|y|\ge r/2$. Hence,
\begin{equation}\label{5.3-I3}
    \begin{aligned}
    I_3
    &\le Cr^{-(p+1)(n-2s)}
        \int_{B_{2r}}b(y)\,dy\le Cr^{-(p+1)(n-2s)}
        \|b\|_{L^{q}(B_{2r})}|B_{2r}|^{1/q'}\\
    &\le Cr^{-(p+1)(n-2s)+n/q'}
     =Cr^{-\sigma}.
\end{aligned}
\end{equation}

Finally, for $y\in\Omega_4$, we have
$|x-y|\ge |y|-r\ge |y|/2$. Thus,
\begin{equation}\label{5.3-I4}
   \begin{aligned}
    I_4
    &\le C\int_{B_{2R}\setminus B_{2r}}
        \frac{b(y)}{|y|^{(p+1)(n-2s)}}\,dy\le C\|b\|_{L^{q}(B_{2R})}
        \left(\int_{B_{2R}\setminus B_{2r}}
        |y|^{-(p+1)(n-2s)q'}\,dy\right)^{1/q'}\\
    &\le C\left(\int_{2r}^{2R}
        \rho^{n-1-(p+1)(n-2s)q'}\,d\rho
        \right)^{1/q'}=C\left(\int_{2r}^{2R}
        \rho^{-1-\sigma q'}\,d\rho\right)^{1/q'}\\
    &\le C
    \begin{cases}
        1, & \sigma<0,\\
        (\log(R/r))^{1/q'}, & \sigma=0,\\
        r^{-\sigma}, & \sigma>0.
    \end{cases}
\end{aligned} 
\end{equation}
Combining \eqref{5.3-I1}-\eqref{5.3-I4}, we obtain
\begin{equation}\label{5.3-I}
    \int_{B_{2R}}
    \frac{b(y)}{|x-y|^{n-2s}|y|^{p(n-2s)}}\,dy
    \le C D_\sigma(|x|).
\end{equation}
Together with \eqref{eq:difference-u}, \eqref{eq:interchange-5.3} and \eqref{5.3-I}, we get \eqref{profileerror}.

Moreover, since $n-2s-\sigma=n/q'-p(n-2s)>0$, we have $r^{n-2s}D_\sigma(r)\to0$ in all
three cases. Dividing \eqref{profileerror} by $\Phi(x)$, we obtain \eqref{th1.3-mu-rep}.

\smallskip
\noindent\emph{Step 4. Removability.}

By \eqref{th1.3-mu-rep}, $\mu=0$ if and only if $u=o(\Phi)$ at the origin. Moreover, if $u$ admits a continuous extension across the origin, then $\mu=0$ by \eqref{th1.3-mu-rep}.

Conversely, if $\mu=0$, then \eqref{atomicbound} and Step 1 yield $u\in L^\infty_\loc(B_1)$, so $h\in L^{q_0}_\loc(B_1)$. Applying Lemma~\ref{regularity} to \eqref{dirac}, we obtain $u\in C(B_1)\cap H^s_\loc(B_1)$.

Since $u\in H^s_\loc(B_1)\cap\Ltail(\R^n)$, both integrals in the first equality of \eqref{energy-5.3} are absolutely convergent. Thus, by \cite[Proposition~4.1 and Remark~4.2]{DEJ} and \eqref{dirac} with $\mu=0$, we obtain, for every $\varphi\in C_c^\infty(B_1)$,
\begin{equation}\label{energy-5.3}
    \E(u,\varphi)=\int_{\R^n}u(-\Delta)^s\varphi\,dx=\int_{B_1}f(x,u)\varphi\,dx.
\end{equation}
Hence $u$ admits a continuous weak extension across the origin.
\end{proof}

\section{Sharpness of the Exponent Range}\label{sec:superexample}

The conditions on $p$ and $q$ in \eqref{range} are sharp even for
$(-\Delta)^s u=-b(x)u^p$. For $p>1$, a power singularity gives a
counterexample beyond the critical line. For $0<p\le1$, a logarithmic
correction gives a counterexample at equality.

\begin{proposition}\label{prop:sharpness}
Let $p>0$ and $1\le q\le\infty$. Suppose that
\begin{equation}\label{p,s,q-range-6.1}
    \begin{cases}
        \displaystyle\frac1{q}+\frac{p(n-2s)}n\ge1,
            & 0<p\le1,\\[6pt]
        \displaystyle\frac1{q}+p-1>\frac{2s}n,
            & p>1.
    \end{cases}
\end{equation}
Then there exist a nonnegative radial coefficient $b\in L^{q}(B_1)$
and a radial solution $u$ satisfying \eqref{class}--\eqref{growth}
with $a\equiv0$ and $f(x,t)=-b(x)t^p$ such that
\begin{equation}\label{eq:sharp-divergence}
    \int_{B_\rho}|h(x)|\,dx
    =\int_{B_\rho}b(x)u(x)^p\,dx=\infty
    \qquad\text{for every }0<\rho<1.
\end{equation}
Consequently, there are no $g\in L^1_\loc(B_1)$
and $\mu\in\R$ such that $(-\Delta)^s u=g+\mu\delta_0$ in
$\mathcal D'(B_1)$.
\end{proposition}

\begin{proof}
By \cite[Lemma~2.1 and Remark~2.2]{CW}, for $0<\beta<n$ with
$\beta\ne n-2s$ we have
\begin{equation}\label{eq:sharp-power}
    (-\Delta)^s |x|^{-\beta}=C_\beta |x|^{-\beta-2s}
    \quad\text{in }\mathcal D'(\R^n\setminus\{0\}),
    \qquad
    C_\beta=2^{2s}
    \frac{\Gamma((n-\beta)/2)\Gamma((\beta+2s)/2)}
         {\Gamma(\beta/2)\Gamma((n-\beta-2s)/2)}.
\end{equation}

\smallskip
\noindent\emph{Step 1. A Power Singularity for $p>1$.}

By \eqref{p,s,q-range-6.1}, we have $(2s-n/q)/(p-1)<n$. We can therefore choose $\beta$ such that
\begin{equation}\label{eq:sharp-beta}
    \max\left\{n-2s,\frac np,\frac{2s-n/q}{p-1}\right\}<\beta<n.
\end{equation}
Set $u(x)=|x|^{-\beta}$ for $x\in\R^n\setminus\{0\}$. Then $u\in\Ltail(\R^n)\cap C^\infty(\R^n\setminus\{0\})$ since $0<\beta<n$. Moreover, $(n-\beta-2s)/2\in(-s,0)$, so $C_\beta<0$.
Thus, setting
\[
    b(x)=|C_\beta|\,|x|^{\beta(p-1)-2s},
    \qquad 0<|x|<1,
\]
we obtain from \eqref{eq:sharp-power} that
\[
    (-\Delta)^s u=C_\beta |x|^{-\beta-2s}=-b(x)u^p
    \quad\text{in }\mathcal D'(B_1\setminus\{0\}).
\]
For $q<\infty$, by \eqref{eq:sharp-beta}, we have
\[
    \int_{B_1}b(x)^{q}\,dx
    =|S^{n-1}|\,|C_\beta|^{q}
      \int_0^1 r^{n-1+q(\beta(p-1)-2s)}\,dr<\infty.
\]
For $q=\infty$, \eqref{eq:sharp-beta} gives $\beta(p-1)-2s>0$, so $\|b\|_{L^\infty(B_1)}\le |C_\beta|$.
Finally, by \eqref{eq:sharp-beta}, for $0<\rho<1$, we get
\[
\int_{B_\rho}b(x)u(x)^p\,dx
    =|S^{n-1}|\,|C_\beta|\int_0^\rho r^{n-1-\beta-2s}\,dr=\infty.
\]

\smallskip
\noindent\emph{Step 2. A Logarithmic Correction for $0<p\le1$.}

Set
\[
    q_*:=\frac{n}{n-p(n-2s)}>1.
\]
It suffices to treat $q=q_*$. 

Fix $0<\varepsilon<n-2s$. For $0<t\le\varepsilon$, set
$c(t):=C_{n-2s-t}$. By \eqref{eq:sharp-power},
\[
    (-\Delta)^s |x|^{2s-n+t}=c(t)|x|^{-n+t}
    \quad\text{in }\mathcal D'(\R^n\setminus\{0\}).
\]
Since $\Gamma(1+t/2)=(t/2)\Gamma(t/2)$, we have, as $t\to 0$,
\[
    \frac{c(t)}t
    =2^{2s-1}\frac{\Gamma(s+t/2)\Gamma((n-t)/2)}
        {\Gamma((n-2s-t)/2)\Gamma(1+t/2)}
    \longrightarrow
    2^{2s-1}\frac{\Gamma(s)\Gamma(n/2)}{\Gamma((n-2s)/2)}>0.
\]
In particular, $c(t)>0$ and $t/c(t)$ is bounded on $(0,\varepsilon]$.
For $x\neq 0$, define
\begin{equation}\label{eq:sharp-profile}
    u(x):=|x|^{2s-n}+\int_0^\varepsilon
        \frac{|x|^{2s-n}-|x|^{2s-n+t}}{c(t)}\,dt=|x|^{2s-n}\left(1-\log |x|\int_0^\varepsilon
        \frac{t}{c(t)}\int_0^1 |x|^{\theta t}\,d\theta\,dt\right).
\end{equation}
Thus, $u(x)\ge |x|^{2s-n}$ for $0<|x|<1$. Moreover, for all $x\neq 0$, 
\begin{equation}\label{u-Tail-6.1}
    \frac{||x|^{2s-n}-|x|^{2s-n+t}|}{c(t)}
    \le C |x|^{2s-n}|\log |x||\max\{1,|x|^\varepsilon\}\in \Ltail(\R^n).
\end{equation}
Thus, combining \eqref{eq:sharp-profile} and \eqref{u-Tail-6.1}, we get $u\in\Ltail(\R^n)\cap C^\infty(\R^n\setminus\{0\})$.

For $\psi\in C_c^\infty(B_1\setminus\{0\})$, 
since $(-\Delta)^{s}|x|^{2s-n}=0$ in $\R^{n}\setminus\{0\}$, we obtain
\begin{equation}\label{eq:sharp-testing}
\begin{aligned}
    \int_{\R^n}u(x)(-\Delta)^s\psi(x)\,dx
    &=\int_0^\varepsilon\int_{\R^n}
        \frac{|x|^{2s-n}-|x|^{2s-n+t}}{c(t)}
        (-\Delta)^s\psi(x)\,dx\,dt\\
    &=-\int_0^\varepsilon\int_{B_1}|x|^{-n+t}\psi(x)\,dx\,dt\\
    &=-\int_{B_1}\frac{1-|x|^\varepsilon}
        {|x|^n\log(1/|x|)}\psi(x)\,dx.
\end{aligned}
\end{equation}
For $0<|x|<1$, since $u(x)\ge |x|^{2s-n}$, set
\[
    b(x):=\frac{1-|x|^\varepsilon}{|x|^n\log(1/|x|)\,u(x)^p}
    \le |x|^{-n/q_*}\frac{1-|x|^\varepsilon}{\log(1/|x|)}.
\]
Then \eqref{eq:sharp-testing} gives \eqref{class} with $h=-bu^p$.
Hence, we have
\begin{equation}\label{eq:sharp-coefficient}
\begin{aligned}
    \int_{B_1}b(x)^{q_*}\,dx
    &\le |S^{n-1}|\int_0^1
        \left(\frac{1-r^\varepsilon}{\log(1/r)}\right)^{q_*}
        \frac{dr}{r}\\
    &=|S^{n-1}|\int_0^\infty
        \left(\frac{1-e^{-\varepsilon z}}{z}\right)^{q_*}\,dz\\
    &\le |S^{n-1}|\int_0^\infty\min\{\varepsilon,z^{-1}\}^{q_*}\,dz
     =|S^{n-1}|\frac{q_*}{q_*-1}\,\varepsilon^{q_*-1}.
\end{aligned}
\end{equation}
For every $0<\rho<1$, we get
\begin{equation}\label{eq:sharp-source}
    \int_{B_\rho}b(x)u(x)^p\,dx
    =|S^{n-1}|\int_{\log(1/\rho)}^\infty
        \frac{1-e^{-\varepsilon z}}{z}\,dz=\infty.
\end{equation}

\smallskip
\noindent\emph{Step 3. Failure of Local Finiteness.}

Suppose that $\nu:=(-\Delta)^s u$ is a locally finite signed Radon measure on $B_1$. In both cases, \eqref{class} gives $\nu=-bu^p\,dx$ on $B_1\setminus\{0\}$. For every $0<\rho<1$,
monotone convergence and \eqref{eq:sharp-divergence} yield
\begin{equation}\label{eq:6.1-final}
    |\nu|(\overline B_\rho)
    \ge \lim_{\eta\downarrow0}
      |\nu|(B_\rho\setminus\overline B_\eta)
    =\lim_{\eta\downarrow0}
      \int_{B_\rho\setminus\overline B_\eta}b(x)u(x)^p\,dx
    =\infty.
\end{equation}
Thus, \eqref{eq:6.1-final} rules out every representation of the form $g\,dx+\mu\delta_0$ with $g\in L^1_\loc(B_1)$ and $\mu\in\R$.
\end{proof}

\appendix
\section{Interior Regularity}\label{app:reg}
Here $O$ is open. Lemma~\ref{energyLone} provides the local energy estimate used in
Lemma~\ref{regularity}. Moreover, Lemma~\ref{regularity} supplies the interior estimate for harmonic
remainders and the regularity assertions in Theorem~\ref{profile}.

We define the seminorm of $H^s(O)$ by
\[
 [v]_{H^s(O)}^2=\iint_{O\times O}\frac{|v(x)-v(y)|^2}{|x-y|^{n+2s}}\,dx\,dy .
\]
\subsection{Local energy estimates}
Now we first establish a local energy estimate for bounded distributional solutions.
\begin{lemma}\label{energyLone}
Let $O$ be open, $v\in\Ltail(\R^n)\cap L^\infty_\loc(O)$ and
$(-\Delta)^s v=g$ in $\mathcal D'(O)$ with $g\in L^1_\loc(O)$. Then
$v\in H^s_\loc(O)$. More precisely, for $B_{2r}(z)\Subset O$, set $K=\|v\|_{L^\infty(B_{2r}(z))}$. Then
\begin{equation}\label{final-A1-show}
    [v]_{H^s(B_r(z))}^2
 \le CK\left(\|g\|_{L^1(B_{2r}(z))}
    +K+\|v\|_{\Ltail(\R^n)}\right),
\end{equation}
where $C>0$ depends only on $n,s,r$ and $z$.
\end{lemma}
\begin{proof}
\emph{Step 1. The Energy Identity.}

Choose $\eta(x)=\eta_0((x-z)/r)$ with a fixed $\eta_0\in C_c^\infty(B_{5/4})$ such that
\[
    0\le\eta\le1,\qquad
    \eta=1\quad\text{on }B_r(z),\qquad
    |\nabla\eta|\le\frac Cr.
\]
Let $0\leq\rho(x)=\tilde\rho(|x|)\in C_c^\infty(B_1)$ satisfy $\int_{\R^n}\rho(x)\,dx=1$. For $0<\epsilon<\min\{r/8,1\}$, set
\[
    \rho_\epsilon(x):=\epsilon^{-n}\rho(x/\epsilon),\qquad
    v_\epsilon:=\rho_\epsilon*v,\qquad
    g_\epsilon:=\rho_\epsilon*(g\one_{B_{2r}(z)}).
\]
For every $x\in B_{7r/4}(z)$, we have $B_\epsilon(x)\subset B_{15r/8}(z)\Subset B_{2r}(z)$. Hence,
\begin{equation}\label{eq:v-epsilon-A1}
    |v_\epsilon(x)|\le\int_{B_\epsilon(x)}
       \rho_\epsilon(x-y)|v(y)|\,dy\le K\int_{B_\epsilon(x)}\rho_\epsilon(x-y)\,dy=K.
\end{equation}
Moreover, by Tonelli's theorem,
\begin{equation}\label{eq:g-L1-A1}
    \begin{aligned}
    \int_{B_{7r/4}(z)}|g_\epsilon(x)|\,dx
    \le\int_{B_{2r}(z)}|g(y)|
        \left(\int_{B_{7r/4}(z)}
        \rho_\epsilon(x-y)\,dx\right)dy\le\|g\|_{L^1(B_{2r}(z))}.
\end{aligned}
\end{equation}
For every $\varphi\in C_c^\infty(B_{7r/4}(z))$, we have $\supp(\rho_\epsilon*\varphi)\subset B_{15r/8}(z)\Subset B_{2r}(z)$. Since the fractional Laplacian commutes with mollification, we obtain
\begin{equation}\label{eq:app-mollified}
    (-\Delta)^s v_\epsilon=g_\epsilon
    \quad\text{in }\mathcal D'(B_{7r/4}(z)).
\end{equation}

We next estimate $\|v_{\epsilon}\|_{\Ltail(\R^{n})}$. By Tonelli's theorem, we have
\begin{equation}\label{eq:app-tail}
\begin{aligned}
    \|v_\epsilon\|_{\Ltail(\R^n)}&\le\int_{B_\epsilon}\rho_\epsilon(\xi)
       \left(\int_{\R^n}
       \frac{|v(y)|}{1+|y+\xi|^{n+2s}}\,dy\right)d\xi\\&\le C\int_{\R^n}
       \frac{|v(y)|}{1+|y|^{n+2s}}\,dy=C\|v\|_{\Ltail(\R^n)}.
\end{aligned}
\end{equation}

Taking $\eta^2v_\epsilon$ as a test function in \eqref{eq:app-mollified}, we obtain
\begin{equation}\label{eq:A1-eta*epsilon}
    \begin{aligned}
    \int_{B_{5r/4}(z)}
      g_\epsilon(x)(\eta^2v_\epsilon)(x)\,dx
    &=\int_{\R^n}v_\epsilon(x)
        (-\Delta)^s(\eta^2v_\epsilon)(x)\,dx\\
    &=\frac{c_{n,s}}2\iint_{\R^n\times\R^n}
      \frac{(v_\epsilon(x)-v_\epsilon(y))
      ((\eta^2v_\epsilon)(x)-(\eta^2v_\epsilon)(y))}
      {|x-y|^{n+2s}}\,dx\,dy.
\end{aligned}
\end{equation}
For any $a,b,\xi,\zeta\in\mathbb R$, we have
\begin{equation}\label{eq:transition-A1}
    (a-b)(\xi^2a-\zeta^2b)
    =(\xi a-\zeta b)^2-ab(\xi-\zeta)^2.
\end{equation}
Taking $a=v_\epsilon(x),b=v_\epsilon(y),\xi=\eta(x),\zeta=\eta(y)$ in \eqref{eq:transition-A1} and using \eqref{eq:A1-eta*epsilon}, we obtain
\begin{equation}\label{eq:app-energy-identity}
\begin{aligned}
    \E(\eta v_\epsilon,\eta v_\epsilon)&=\int_{B_{5r/4}(z)}g_\epsilon(x)(\eta^2v_\epsilon)(x)\,dx+\frac{c_{n,s}}2\iint_{\R^n\times\R^n}\frac{v_\epsilon(x)v_\epsilon(y)|\eta(x)-\eta(y)|^2}{|x-y|^{n+2s}}\,dx\,dy.\\
    &=:J_{1}+\frac{c_{n,s}}2J_{2}
\end{aligned}
\end{equation}
\smallskip
\noindent\emph{Step 2. The Energy Estimate.}

We now estimate $J_1$ and $J_2$ respectively. By \eqref{eq:v-epsilon-A1} and \eqref{eq:g-L1-A1}, we have
\begin{equation}\label{eq:app-source}
\begin{aligned}
    |J_{1}|\le K\int_{B_{5r/4}(z)}|g_\epsilon(x)|\,dx\le K\|g\|_{L^1(B_{2r}(z))}.
\end{aligned}
\end{equation}

It remains to estimate $J_2$. Since $\supp\eta\subset B_{5r/4}(z)$, we have
\begin{equation}\label{A9-A1}
    \begin{aligned}
    |J_{2}|&\leq\iint_{B_{7r/4}(z)\times B_{7r/4}(z)}\frac{|v_\epsilon(x)v_\epsilon(y)||\eta(x)-\eta(y)|^2}{|x-y|^{n+2s}}\,dx\,dy\\
    &\quad+2\int_{B_{5r/4}(z)}\int_{\R^n\setminus B_{7r/4}(z)}\frac{|v_\epsilon(x)v_\epsilon(y)|\eta(x)^2}{|x-y|^{n+2s}}\,dy\,dx=:I_1+2I_2.
\end{aligned}
\end{equation}

For $I_1$, by \eqref{eq:v-epsilon-A1} and the choice of $\eta$, we have
\begin{equation}\label{eq:app-I1}
    I_1\le K^2
    \iint_{\R^n\times\R^n}
    \frac{|\eta(x)-\eta(y)|^2}{|x-y|^{n+2s}}\,dx\,dy
    \le CK^2.
\end{equation}

We next estimate $I_2$. For $x\in B_{5r/4}(z)$ and $y\in\R^n\setminus B_{7r/4}(z)$, we have
$|x-y|\ge r/2$ and hence, $1+|y|\le 1+|z|+\frac{5r}{4}+|x-y|\le C|x-y|.$ Then,
\begin{equation}\label{basic-A1}
    \frac1{|x-y|^{n+2s}}
    \le\frac{C}{1+|y|^{n+2s}}.
\end{equation}
Thus, by \eqref{eq:app-tail} and \eqref{basic-A1},
\begin{equation}\label{eq:app-I2}
\begin{aligned}
    I_2
    &\le K\int_{B_{5r/4}(z)}\int_{\R^n\setminus B_{7r/4}(z)}\frac{|v_\epsilon(y)|}{|x-y|^{n+2s}}\,dy\,dx\le CK\int_{\R^n}\frac{|v_\epsilon(y)|}{1+|y|^{n+2s}}\,dy\\
    &\le CK\|v_\epsilon\|_{\Ltail(\R^n)}\le CK\|v\|_{\Ltail(\R^n)}.
\end{aligned}
\end{equation}

Combining \eqref{eq:app-energy-identity}-\eqref{eq:app-I1} and \eqref{eq:app-I2},
we obtain
\begin{equation}\label{eq:app-uniform-energy}
\begin{aligned}
    \E(\eta v_\epsilon,\eta v_\epsilon)\le C\left(|J_{1}|+|J_{2}|\right)\le CK\left(\|g\|_{L^1(B_{2r}(z))}+CKr^{n-2s}+C\|v\|_{\Ltail(\R^n)}\right).
\end{aligned}
\end{equation}

We now pass to the limit as $\epsilon\to0$. Since $\eta=1$ on $B_r(z)$, we have
\begin{equation}\label{last-A1}
    \begin{aligned}
[v_\epsilon]_{H^s(B_r(z))}^2\le\iint_{\R^n\times\R^n}\frac{|\eta(x)v_\epsilon(x)-\eta(y)v_\epsilon(y)|^2}{|x-y|^{n+2s}}\,dx\,dy=C\E(\eta v_\epsilon,\eta v_\epsilon).
\end{aligned}
\end{equation}
Since $v_\epsilon\to v$ a.e.\ in $\R^n$ as $\epsilon\to0$, together with Fatou's lemma, \eqref{eq:app-uniform-energy} and \eqref{last-A1}, we get
\begin{equation}
    \begin{aligned}
[v]_{H^s(B_r(z))}^2&\le\liminf_{\epsilon\downarrow0}[v_\epsilon]_{H^s(B_r(z))}^2\le C\liminf_{\epsilon\downarrow0}
        \E(\eta v_\epsilon,\eta v_\epsilon)\\
    &\le CK\left(\|g\|_{L^1(B_{2r}(z))}
        +K+\|v\|_{\Ltail(\R^n)}\right).
\end{aligned}
\end{equation}
This implies \eqref{final-A1-show}. Moreover, since $v\in L^\infty_\loc(O)\subset L^2_\loc(O)$ and $B_{2r}(z)\Subset O$ was arbitrary, we conclude that
$v\in H^s_\loc(O)$.
\end{proof}

\subsection{Interior Hölder estimates}
We now derive the interior H\"older and $H^s$ estimates
under a stronger integrability assumption on $g$.
\begin{lemma}\label{regularity}
If $v\in\Ltail(\R^n)$, $(-\Delta)^s v=g$ in $\mathcal D'(O)$, and $g\in L^r_\loc(O)$ with $n/(2s)<r\leq\infty$, then for all $0<\theta<\min\{2s-n/r,1\}$, we have
\[
 v\in C^\theta_\loc(O)\cap H^s_\loc(O).
\]
Moreover, for $B_d(x_0)\Subset B_D(x_0)\Subset O$,
\begin{equation}\label{main-A2}
\|v\|_{C^\theta(B_d(x_0))}+\|v\|_{H^s(B_d(x_0))}\le C\left(\|g\|_{L^r(B_D(x_0))}
 +(1+|x_0|^{n+2s})\|v\|_{\Ltail(\R^{n})}\right),
\end{equation}
where $C>0$ depends only on $n,s,r,\theta,d,D$.
\end{lemma}
\begin{proof}
For simplicity, we assume that $x_0=0$, $d=1/2$ and $D=3$. The particular choice of these radii is immaterial, as the general case follows by translation, scaling and a standard finite covering argument.

We first establish the interior estimates on fixed concentric balls. Suppose that $B_3\subset O$. Choose $\eta\in C_c^\infty(B_2)$ such that $0\le\eta\le1$ and $\eta=1$ on $B_{3/2}$.
Set
\[
    F(x):=
    \begin{cases}
        \eta(x)g(x), & x\in B_2,\\
        0, & x\in\R^n\setminus B_2,
    \end{cases}
\]
and
\[
    z(x):=(\Phi*F)(x)=\int_{B_2}\Phi(x-y)F(y)\,dy,\qquad H:=v-z.
\]
Let $r'$ be the conjugate exponent of $r$, with the convention that $1/r=0$ and $r'=1$ when $r=\infty$. By H\"older's inequality,
\begin{equation}\label{eq:F-A2}
    \|F\|_{L^1(B_2)}\le |B_2|^{1/r'}\|F\|_{L^r(B_2)}\le C\|g\|_{L^r(B_2)}.
\end{equation}
Applying \eqref{fundamental} with $R=2$
to the measure $F(y)\,dy$, we obtain
\[
    (-\Delta)^s z=F
    \quad\text{in }\mathcal D'(B_2).
\]
Since $F=g$ in $B_{3/2}$, we have
\begin{equation}\label{eq:app-harmonic}
    (-\Delta)^s H
    =(-\Delta)^s v-(-\Delta)^s z
    =g-F=0
    \quad\text{in }\mathcal D'(B_{3/2}).
\end{equation}

\smallskip
\noindent\emph{Step 1. Estimates for the Riesz Potential.}

Set
\[
    \lambda:=2s-\frac nr>0.
\]
Since $r>\frac{n}{2s}$, we have $(n-2s)r'<n$ and $\frac{n}{r'}-(n-2s)=\lambda$. For every $x\in\R^n$, H\"older's inequality gives
\begin{equation}\label{eq:app-z-bound}
\begin{aligned}
    |z(x)|&\le C\|F\|_{L^r(B_2)}\left(\int_{B_2}\frac{dy}{|x-y|^{(n-2s)r'}}\right)^{1/r'}\\
    &\le C\|F\|_{L^r(B_2)}\left(\int_{B_1(x)}\frac{dy}{|x-y|^{(n-2s)r'}}+|B_2|\right)^{1/r'}\le C\|F\|_{L^r(B_2)}.
\end{aligned}
\end{equation}

We next estimate the H\"older seminorm of $z$.
For $x,x'\in B_1$ with
\[
    0<\rho:=|x-x'|<\frac14,
\]
set
\[
    N:=B_{2\rho}(x)\cup B_{2\rho}(x').
\]
Then $N\subset B_{3\rho}(x)\cap B_{3\rho}(x')\subset B_2$. We split the integral as follows.
\begin{equation}\label{eq:app-z-split}
\begin{aligned}
    |z(x)-z(x')|
    &\le\int_N
        |\Phi(x-y)-\Phi(x'-y)||F(y)|\,dy\\
    &\quad+\int_{B_2\setminus N}
        |\Phi(x-y)-\Phi(x'-y)||F(y)|\,dy=:I_1+I_2.
\end{aligned}
\end{equation}

For $I_1$, by H\"older's inequality,
\begin{equation}\label{eq:app-z-I1}
\begin{aligned}
    I_1&\le C\int_N\left(\frac1{|x-y|^{n-2s}}+\frac1{|x'-y|^{n-2s}}\right)|F(y)|\,dy\\
    &\le C\|F\|_{L^r(B_2)}\left[\left(\int_{B_{3\rho}(x)}\frac{dy}{|x-y|^{(n-2s)r'}}\right)^{1/r'}+\left(\int_{B_{3\rho}(x')}\frac{dy}{|x'-y|^{(n-2s)r'}}\right)^{1/r'}\right]\\
    &\le C\|F\|_{L^r(B_2)}\left(\int_0^{3\rho}t^{n-1-(n-2s)r'}\,dt\right)^{1/r'}=C\|F\|_{L^r(B_2)}\rho^\lambda.
\end{aligned}
\end{equation}

For $I_2$, note that for all $y\in B_2\setminus N$ and $t\in[0,1]$, we have
\begin{equation}
    \begin{aligned}
    |x+t(x'-x)-y|\ge |x-y|-t|x'-x|\ge |x-y|-\rho\ge\frac12|x-y|.
\end{aligned}
\end{equation}
Thus,
\begin{equation}
    \begin{aligned}
    |\Phi(x-y)-\Phi(x'-y)|\le |x-x'|\int_0^1|\nabla\Phi(x+t(x'-x)-y)|\,dt\le C\rho |x-y|^{2s-n-1}.
\end{aligned}
\end{equation}
Hence,
\begin{equation}\label{eq:app-z-I2}
\begin{aligned}
    I_2
    &\le C\rho\int_{B_2\setminus N}
        \frac{|F(y)|}{|x-y|^{n-2s+1}}\,dy\le C\rho\|F\|_{L^r(B_2)}
        \left(\int_{B_2\setminus N}
        \frac{dy}{|x-y|^{(n-2s+1)r'}}\right)^{1/r'}\\
    &\le C\rho\|F\|_{L^r(B_2)}
        \left(\int_{2\rho}^3
        t^{n-1-(n-2s+1)r'}\,dt\right)^{1/r'}=C\rho\|F\|_{L^r(B_2)}
        \left(\int_{2\rho}^3
        t^{(\lambda-1)r'-1}\,dt\right)^{1/r'}.
\end{aligned}
\end{equation}
A direct calculation yields
\begin{equation}\label{t-int-A2}
    \begin{aligned}
    \int_{2\rho}^3t^{(\lambda-1)r'-1}\,dt
    &\le
    \begin{cases}
        C\rho^{(\lambda-1)r'}, & 0<\lambda<1,\\
        C(1+|\log\rho|), & \lambda=1,\\
        C, & \lambda>1.
    \end{cases}
\end{aligned}
\end{equation}
Substituting \eqref{t-int-A2} into \eqref{eq:app-z-I2}, we get that, for every $0<\theta<\min\{\lambda,1\}$,
\begin{equation}\label{eq:I2-A2}
    I_2\le C\|F\|_{L^r(B_2)}\rho^{\theta}
\end{equation}
Hence, by \eqref{eq:app-z-split}, \eqref{eq:app-z-I1} and \eqref{eq:I2-A2}, we get
\begin{equation}\label{eq:small-A2}
    |z(x)-z(x')|\le C\|F\|_{L^r(B_2)}|x-x'|^\theta\qquad\text{if }0<|x-x'|<\frac14.
\end{equation}
If $|x-x'|\ge1/4$, then \eqref{eq:app-z-bound} gives
\begin{equation}\label{eq:big-A2}
    \begin{aligned}
    |z(x)-z(x')|
    \le2\|z\|_{L^\infty(B_1)}\le C\|F\|_{L^r(B_2)}\le C\|F\|_{L^r(B_2)}|x-x'|^\theta.
\end{aligned}
\end{equation}
Combining \eqref{eq:F-A2}, \eqref{eq:app-z-bound}, \eqref{eq:small-A2} and \eqref{eq:big-A2}, we conclude that
\begin{equation}\label{fullpotentialholder}
\begin{aligned}
    \|z\|_{C^\theta(B_1)}
    =\|z\|_{L^\infty(B_1)}
      +\sup_{\substack{x,x'\in B_1\\x\ne x'}}
        \frac{|z(x)-z(x')|}{|x-x'|^\theta}\le C\|F\|_{L^r(B_2)}
    \le C\|g\|_{L^r(B_2)}.
\end{aligned}
\end{equation}

\smallskip
\noindent\emph{Step 2. Estimates for the \(s\)-Harmonic Part.}

By \eqref{eq:app-z-bound}, we have
\[
\begin{aligned}
    \|z\|_{\Ltail(\R^n)}\le\|z\|_{L^\infty(\R^n)}
        \int_{\R^n}\frac{dx}{1+|x|^{n+2s}}\le C\|F\|_{L^r(B_2)}
    \le C\|g\|_{L^r(B_2)}.
\end{aligned}
\]
It follows that
\begin{equation}\label{eq:app-H-tail}
    \|H\|_{\Ltail(\R^n)}
    \le\|v\|_{\Ltail(\R^n)}
       +C\|g\|_{L^r(B_2)}.
\end{equation}

By \eqref{eq:app-harmonic} and the fractional Weyl lemma
\cite[Lemma~4.1]{LLWX}, we have $H\in C^\infty(B_{3/2})$. For each $x\in B_1$, since $B_{1/2}(x)\Subset B_{3/2}$, applying Fall's interior derivative estimate \cite[Lemma~3.1]{Fall} to $H(x+\cdot)$ with $R=1/2$ gives, for every multi-index $\gamma$ with $|\gamma|\le2$,
\begin{equation}\label{A2-H-sup}
    |D^\gamma H(x)|\le C\int_{\R^n\setminus B_{1/8}(x)}\frac{|H(y)|}{|x-y|^{n+2s}}\,dy\le C\|H\|_{\Ltail(\R^n)},
\end{equation}
Taking the supremum over $x\in B_1$ in \eqref{A2-H-sup} and using $C^2(\overline{B_1})\subset C^{1,s}(\overline{B_1})$, we conclude that
\begin{equation}\label{H-C1,s-A2}
    \|H\|_{C^{1,s}(B_1)}
    \le C\|H\|_{\Ltail(\R^n)}.
\end{equation}
Consequently, for every $0<\theta<1$, combining \eqref{eq:app-H-tail} and \eqref{H-C1,s-A2},
\begin{equation}\label{H-theta-A2}
   \begin{aligned}
    \|H\|_{C^\theta(B_1)}\le C\|H\|_{C^{1,s}(B_1)}\le C\left(\|v\|_{\Ltail(\R^n)}+\|g\|_{L^r(B_2)}\right).
\end{aligned} 
\end{equation}
For $0<\theta<\min\{1,\lambda\}$, combining \eqref{H-theta-A2} with \eqref{fullpotentialholder}, we get
\begin{equation}\label{eq:app-v-holder}
\begin{aligned}
\|v\|_{C^\theta(B_1)}\le\|z\|_{C^\theta(B_1)}+\|H\|_{C^\theta(B_1)}\le C\left(\|v\|_{\Ltail(\R^n)}+\|g\|_{L^r(B_2)}\right).
\end{aligned}
\end{equation}

\smallskip
\noindent\emph{Step 3. 	The Local Energy Estimate.}

Since $z\in L^\infty(\R^n)$ and $H\in C^\infty(B_{3/2})$, we have $v=z+H\in L^\infty_\loc(B_{3/2})$. Set $K:=\|v\|_{L^\infty(B_1)}$. Applying Lemma~\ref{energyLone} with $B_{1/2}\Subset B_1\Subset B_{3/2}$ and using \eqref{eq:app-v-holder}, we obtain
\begin{equation}
    \begin{aligned}
    [v]_{H^s(B_{1/2})}^2
    &\le CK\left(
        \|g\|_{L^1(B_1)}
        +K+\|v\|_{\Ltail(\R^n)}
    \right)\\
    &\le CK\left(
        \|g\|_{L^r(B_2)}
        +K+\|v\|_{\Ltail(\R^n)}
    \right)\le C\left(
        \|g\|_{L^r(B_2)}
        +\|v\|_{\Ltail(\R^n)}
    \right)^2.
\end{aligned}
\end{equation}
Together with \eqref{eq:app-v-holder}, we obtain
\begin{equation}\label{eq:app-fixed-ball}
    \|v\|_{C^\theta(B_{1/2})}
    +\|v\|_{H^s(B_{1/2})}
    \le C\left(
        \|g\|_{L^r(B_3)}
        +\|v\|_{\Ltail(\R^n)}
    \right).
\end{equation}
For the general case, since for $\rho=(D-d)/4$ and $a\in\overline{B_d(x_0)}$, we have
\[
    1+|a+\rho x|^{n+2s}
    \le C(1+|x_0|^{n+2s})(1+|x|^{n+2s}).
\]
Hence, we have
\begin{equation}\label{eq:last-A2}
\begin{aligned}
    \|v(a+\rho\,\cdot)\|_{\Ltail(\R^n)}
    &\le C(1+|x_0|^{n+2s})
    \int_{\R^n}
    \frac{|v(a+\rho x)|}{1+|a+\rho x|^{n+2s}}\,dx\\
    &\le C(1+|x_0|^{n+2s})\|v\|_{\Ltail(\R^n)}.
\end{aligned}
\end{equation}
\eqref{main-A2} follows by a standard finite covering argument using \eqref{eq:app-fixed-ball} and \eqref{eq:last-A2}.
\end{proof}

{\bf{Acknowledgments.}} 
All authors are partially supported by the National Natural Science Foundation of China (Grant No. W2531006, 12250710674 and 12031012) and the Institute of Modern Analysis-A Frontier Research Center of Shanghai.

\medskip
{\bf AI disclosure statement.}
The authors acknowledge the use of OpenAI to assist with language editing and manuscript preparation. All mathematical results and proofs were reviewed and verified by the authors, who take full
responsibility for the content of the manuscript.

\medskip
{\bf Data availability statement.} No data was used for the research described in the article.

\medskip
{\bf Conflict of interest statement.} On behalf of all authors, the corresponding author states that there is no conflict of interest.

\end{document}